\documentclass[11pt,a4paper]{article}
\usepackage[T1]{fontenc}
\usepackage{iftex}
\ifPDFTeX
  \usepackage[utf8]{inputenc}
\fi
\usepackage{lmodern,microtype}
\usepackage[margin=27mm,headheight=15pt]{geometry}
\usepackage{amsmath,amssymb,amsthm,mathtools,bm}
\usepackage{enumitem,mathrsfs}
\usepackage{cite,graphicx}
\usepackage{textcomp}
\usepackage[hidelinks,unicode]{hyperref}
\usepackage{fancyhdr}
\hypersetup{pdftitle={New General Maximum Principles for Optimal Control of Stochastic Differential Equations with Random Jumps \textemdash{} A Random Field Approach},pdfsubject={Stochastic optimal control of jump diffusions},pdfkeywords={stochastic maximum principle, controlled jumps, predictable control, spike variation},pdfauthor={Xinyu Ma, Qingxin Meng, Shanjian Tang}}
\allowdisplaybreaks[2]
\numberwithin{equation}{section}
\newtheorem{theorem}{Theorem}[section]
\newtheorem{proposition}[theorem]{Proposition}
\newtheorem{lemma}[theorem]{Lemma}
\newtheorem{corollary}[theorem]{Corollary}
\theoremstyle{definition}
\newtheorem{assumption}{Assumption}

\newtheoremstyle{boldremark}
  {\glueexpr\topsep/2\relax}{\glueexpr\topsep/2\relax}
  {\normalfont}{}{\bfseries}{.}{ }{}
\theoremstyle{boldremark}
\newtheorem{remark}[theorem]{Remark}
\newcommand{\E}{\mathbb E}
\newcommand{\R}{\mathbb R}
\newcommand{\PP}{\mathbb P}
\newcommand{\F}{\mathcal F}
\newcommand{\cP}{\mathcal P}
\newcommand{\cE}{\mathcal E}
\newcommand{\HH}{\mathcal H}
\newcommand{\costop}[3]{\mathcal G(#1,#2,#3)[\Phi,\Psi,K]}
\newcommand{\jumpop}[4]{\mathcal I(#1,#2,#3,#4)[\Phi,K]}
\newcommand{\borel}{\mathscr B}
\newcommand{\diffG}[3]{\Delta\mathcal G_{#1}(#2,#3)}
\newcommand{\VV}{\mathcal V}
\newcommand{\dd}{\,\mathrm d}

\newcommand{\dt}{\,\mathrm dt}
\newcommand{\tn}{\widetilde N}
\newcommand{\one}{\mathbf 1}
\newcommand{\ip}[2]{\langle #1,#2\rangle}

\newcommand{\doi}[1]{\href{https://doi.org/#1}{\nolinkurl{#1}}}
\newcommand{\bu}{\bar u}
\newcommand{\bx}{\bar X}

\title{New General Maximum Principles for Optimal Control\\[2pt]
of Stochastic Differential Equations with Random Jumps\\[2pt]
\textemdash\enspace A Random Field Approach\thanks{This work is partially supported by the National Natural Science Foundation of China (Nos.~12631016, 11631004, 12671534 and 12271158).}}
\author{Xinyu Ma\thanks{School of Mathematical Sciences, Zhejiang Normal University, Jinhua 321004, China.\newline \emph{E-mail:} \texttt{mxyzfd@163.com}.}
\and Qingxin Meng\thanks{Corresponding author. Department of Mathematical Sciences, Huzhou Normal University, Huzhou 313000, China. \emph{E-mail:} \texttt{mqx@huznu.edu.cn}.}
\and Shanjian Tang\thanks{Department of Finance and Control Sciences, School of Mathematical Sciences, Fudan University, Shanghai 200433, China. \emph{E-mail:} \texttt{sjtang@fudan.edu.cn}.}}
\date{}
\begin{document}
\maketitle
\thispagestyle{fancy}
\setlength{\abovedisplayskip}{9pt plus 2pt minus 3pt}
\setlength{\belowdisplayskip}{9pt plus 2pt minus 3pt}
\vspace{-20pt}
\begin{abstract}
\leftskip=-24pt \rightskip=-24pt \baselineskip=11pt\relax
\looseness=-1 \spaceskip=2.8pt plus 1.5pt minus 1pt\relax A new general stochastic maximum principle is derived for optimal predictable control of stochastic differential equations with random jumps. The control domain is not necessarily convex, and both the diffusion and the jump coefficients may depend on the control. Using spike variations of the optimal control, we directly derive the optimality condition from the Hamiltonian representation for the difference $J(u)-J(\bar u)$ of the cost functional between two admissible controls. To this end, following Peng (\emph{LNCIS}~144 (1990), 724--732), we consider the random field defined by the conditional expected cost of the optimal control $\bar u$. Under suitable regularity and invertibility assumptions on the system coefficients and the cost functions, we construct the random field by the method of Chen and Tang (\emph{MCRF}~5 (2015), 401--434), and use the It\^o--Wentzell formula to get the Hamiltonian representation for $J(u)-J(\bar u)$. For an optimal pair $(\bx,\bu)$ and each $v\in U$, our maximum condition contains the following new term
\[
 \mathop{\vcenter{\hbox{\scalebox{1.5}{$\displaystyle\int$}}}}\nolimits_{\mkern-12mu E}\!\left\{\begin{aligned}
 &\VV_t^e\big(\bx_{t-}+c(t,\bx_{t-},v,e)\big)
       -\VV_t^e\big(\bx_{t-}+c(t,\bx_{t-},\bu_t,e)\big)\\
 &\quad{}-\Big\langle D\VV_t^e\big(\bx_{t-}+c(t,\bx_{t-},\bu_t,e)\big),\,
 c(t,\bx_{t-},v,e)-c(t,\bx_{t-},\bu_t,e)\Big\rangle
\end{aligned}\right\}\,\nu(\mathrm de),\rule[-17.83353pt]{0pt}{17.83353pt}
\]
\setlength{\abovedisplayskip}{4.167pt plus 2pt minus 1pt}\setlength{\belowdisplayskip}{4.167pt plus 2pt minus 1pt}%
where $\VV_t^e$ is the random field immediately after a jump with mark $e$. A counterexample is given to show that the integrand cannot in general be replaced by the quadratic term in the Taylor expansion
\[
 \medmuskip=2mu \thinmuskip=1.55mu
 \tfrac12 D^2\VV_t^e\big(\bx_{t-}+c(t,\bx_{t-},\bu_t,e)\big)
 \big[c(t,\bx_{t-},v,e)-c(t,\bx_{t-},\bu_t,e),\,
 c(t,\bx_{t-},v,e)-c(t,\bx_{t-},\bu_t,e)\big].
\]
We also derive the first- and second-order adjoint equations.
\end{abstract}


\section{Introduction}

We study optimal predictable control of jump diffusions. The control may enter both the diffusion and the jump coefficients. Our main concern is how a change in jump size affects the cost functional under spike variations of the control.

Fix $T>0$ and $x_0\in\R^n$. Let $U$ be a nonempty Borel subset of $\R^m$. On a complete probability space $(\Omega,\F,\PP)$, let $W=(W^1,\ldots,W^d)$ be a standard Brownian motion and $N$ an independent Poisson random measure on $(0,T]\times E$ with intensity $\mathrm dt\,\nu(\mathrm de)$. Here $(E,\cE)$ is a standard Borel space and $\nu(E)<\infty$. Let $\mathbb F=(\F_t)_{0\le t\le T}$ be the usual augmentation of the filtration generated by $W$ and $N$, and let $\tn(\mathrm dt,\mathrm de)=N(\mathrm dt,\mathrm de)-\mathrm dt\,\nu(\mathrm de)$.

For $t\in[0,T]$, consider the controlled stochastic differential equation
\begingroup
\small
\begin{equation}\label{eq:state}
 \medmuskip=2mu \thickmuskip=3mu \thinmuskip=2mu
 X_t^u=x_0+\int_0^t b(s,X_{s-}^u,u_s)\,\mathrm ds+\sum_{j=1}^d\int_0^t \sigma^j(s,X_{s-}^u,u_s)\,\mathrm dW_s^j+\int_{(0,t]}\int_E c(s,X_{s-}^u,u_s,e)\,\tn(\mathrm ds,\mathrm de),
\end{equation}
\endgroup
and the cost functional
    \begin{align}
 J(u)={}&\E\left[g(X_T^u)+
          \int_0^T f(t,X_{t-}^u,u_t)\dt\right].\label{eq:cost}
\end{align}
Here $X^u$ is the state process and $u$ is a predictable control process with values in $U$. Write $\sigma=(\sigma^1,\ldots,\sigma^d)$. The coefficients $b,\sigma^j,c$ are $\R^n$-valued, and the running cost $f$ and terminal cost $g$ are real-valued. All may be random. We usually omit $\omega$.

We seek necessary conditions for an admissible control to minimize $J$. The control domain $U$ need not be convex or compact.

For diffusions, a spike variation on an interval of length $\varepsilon$ may produce a state variation of order $\sqrt{\varepsilon}$ in $L^2$ when the diffusion coefficient depends on the control. Quadratic terms in the state variation can therefore affect the cost at order $\varepsilon$. Peng~\cite[Theorem~3]{Peng1990} used a second-order adjoint equation to establish a general stochastic maximum principle in this case. See also Yong and Zhou~\cite[Chapter~3]{YongZhou1999} and, for backward stochastic differential equations (BSDEs) in optimal control, \cite{PardouxPeng1990,Peng1993}.

To our knowledge, Tang and Li~\cite{TangLi1994} were the first to study predictable controls of jump diffusions with a not necessarily convex control domain and control-dependent diffusion and jump coefficients. To obtain a maximum principle, they followed Peng~\cite{Peng1990} in using first- and second-order state variations and the corresponding adjoint equations. In estimating the state variations, they used the third inequality in \cite[p.~1452, (2.10)]{TangLi1994} for the compensated Poisson integral. The isometry gives the estimate at $p=1$, but the asserted bound for the $2p$-th moment fails in general for $p>1$.

To see the difficulty, consider the scalar equation
\[
 \mathrm dX_t^u=\int_E u_t\,\tn(\mathrm dt,\mathrm de),\qquad X_0^u=0,\quad U=\{0,1\}.
\]
Suppose $\nu(E)>0$. Let $u^\varepsilon=\one_I$ be a spike variation of $\bar u\equiv0$ on an interval $I\subset(0,T]$ of length $\varepsilon$. The change in the terminal state is
\[
 Z_I=X_T^{u^\varepsilon}-X_T^{\bar u}=N(I\times E)-\nu(E)\varepsilon.
\]
Since $N(I\times E)$ is Poisson with mean $\nu(E)\varepsilon$,
\[
 \E Z_I^2=\nu(E)\varepsilon,\qquad \E Z_I^4=\nu(E)\varepsilon+3\nu(E)^2\varepsilon^2.
\]
Thus $\E Z_I^4$ is of order $\varepsilon$. For $p=2$, the estimate in \cite[(2.10)]{TangLi1994} would give $O(\varepsilon^2)$. More generally, for any $p>1$, as $\varepsilon\downarrow0$,
\begin{align*}
 \E\left|\int_I\!\int_E \tn(\mathrm dt,\mathrm de)\right|^{2p}
    &=\nu(E)\varepsilon+O(\varepsilon^2),\\
 \E\left|\int_I\mathrm dW_t^j\right|^{2p}
    &=C_p\varepsilon^p,
\end{align*}
where $C_p=\E|G|^{2p}$ and $G\sim\mathcal N(0,1)$.

Exactly one jump occurs in $I$ with probability $\nu(E)\varepsilon e^{-\nu(E)\varepsilon}$. On this event, $Z_I=1-\nu(E)\varepsilon$ tends to one. To see the effect on the cost, take zero running cost and terminal costs $g_\pm=\pm\chi$, where $\chi\in C_c^\infty(\R)$ vanishes near zero and $\chi(1)>0$. For the corresponding cost functionals $J_\pm$, conditioning on the number of jumps gives
\[
 J_\pm(u^\varepsilon)-J_\pm(\bar u)
 =\pm\nu(E)\varepsilon e^{-\nu(E)\varepsilon}\chi(1-\nu(E)\varepsilon)+O(\varepsilon^2)
 =\pm\nu(E)\chi(1)\varepsilon+O(\varepsilon^2).
\]
The two terminal costs have identical derivatives of every order at zero, yet the coefficients of $\varepsilon$ in the two cost increments have opposite signs. Thus no finite-order Taylor expansion of the terminal cost at the unperturbed state suffices in general. In fact, the maximum condition in \cite[(2.37)]{TangLi1994} can fail (Section~\ref{subsec:cubic-counterexample}).

For progressively measurable controls, Song, Tang and Wu~\cite[p.~2183, Theorem~5.2, (5.7)]{STW2020} derived a maximum principle by leaving the control unchanged at jump times, as in their equation~(4.1) on p.~2176. As they note in their Section~6, their condition gives no information about the optimal control at those times. For related results see \cite{SongWu2022,SongWu2023,ChenDuHuangWu2024,ChenShiWu2025,ZhengShi2023,WangSiShi2026} and, for partial observation, \cite{Tang1998,LinShi2026,LinShiCorrigendum2026}.

For predictable controls $u$ and $\bar u$, however, the compensation formula gives
\[ \E\int_0^T\!\!\int_E\one_{\{u_t\ne\bar u_t\}}N(\mathrm dt,\mathrm de)=\nu(E)\,\E\int_0^T\one_{\{u_t\ne\bar u_t\}}\dt. \]
Thus, if $\nu(E)>0$, two predictable controls that agree at every jump time agree $\PP\otimes\mathrm dt$-almost everywhere. We show that the maximum condition for predictable controls involves the exact Taylor remainder of the conditional cost field immediately after the jump. In general, this remainder cannot be replaced by its quadratic approximation.

For diffusions, Mou and Yong~\cite[Lemma~3.1 and Theorem~4.1]{MouYong2007} represented $J(u)-J(\bar u)$ in terms of the Hamiltonian and the adjoint processes and derived a variational formula for a suitable family of spike variations. Alia and Alia~\cite[Lemma~5.1]{AliaAlia2020} used random fields to evaluate the cost of a spike variation when the diffusion coefficient is independent of the control.

We derive the variational inequality from $J(u)-J(\bar u)$ without expanding the perturbed state process. Following Peng~\cite[Section~3.1]{PengField1990}, we denote by $\Phi_t(x)$ the conditional expected cost on $[t,T]$ starting from $x$ at time $t$ under a fixed admissible control $\bar u$. Thus $\Phi$ need not coincide with the value function (see Meng et al.~\cite{MengDongShenTang2023}). Under Assumptions~\ref{ass:measurability}, \ref{ass:basic} and~\ref{ass:classical-jump} for $\bar u$, we construct $\Phi$ by the method of Chen and Tang~\cite{ChenTang2015}. Applying the It\^o--Wentzell formula to $\Phi_t(X_t^u)$ gives an exact representation of $J(u)-J(\bar u)$ for every admissible $u$ (Theorem~\ref{thm:identity}).

Let $(\bx,\bu)$ be an optimal pair. We apply \eqref{eq:identity} to spike variations of $\bu$.
Since the random field $\Phi$ may itself jump, we compare the two costs using the same field immediately after the jump. If $K$ is the integrand with respect to $\tn$ in the equation for $\Phi$, this field for a jump with mark $e$ is
\begin{equation}\label{eq:postjump-field}
 \VV_t^e=\Phi_{t-}+K_t(\cdot,e).
\end{equation}
The control values $\bu_t$ and $v$ lead to the respective states
\[
 \bx_{t-}+c(t,\bx_{t-},\bu_t,e) \qquad\text{and}\qquad \bx_{t-}+c(t,\bx_{t-},v,e).
\]
By Theorem~\ref{thm:maximum}, outside a single $\PP\otimes\mathrm dt$-null set, for every $v\in U$,
\begin{equation}\label{eq:intro-main}
\begin{aligned}
 &\HH(t,\bx_{t-},v,p_{t-},q_t,r_t)-\HH(t,\bx_{t-},\bu_t,p_{t-},q_t,r_t)
 +\int_E\mathcal R_t(e,v)\,\nu(\mathrm de)\\
 &\quad{}+\frac12\sum_{j=1}^d\Big\langle P_{t-}\big[\sigma^j(t,\bx_{t-},v)-\sigma^j(t,\bx_{t-},\bu_t)\big],
 \sigma^j(t,\bx_{t-},v)-\sigma^j(t,\bx_{t-},\bu_t)\Big\rangle\ge 0.
\end{aligned}
\end{equation}
\par\newpage\noindent
\begingroup\clubpenalty=10000
Here $\HH$ is the Hamiltonian, and $(p,q,r)$ and $(P,Q,R)$ are the first- and second-order adjoint processes, respectively. The new term is the integral of
\[
\begin{aligned}
 \mathcal R_t(e,v)
  &={}\VV_t^e\big(\bx_{t-}+c(t,\bx_{t-},v,e)\big)-\VV_t^e\big(\bx_{t-}+c(t,\bx_{t-},\bu_t,e)\big)\\
  &\quad-\Big\langle D\VV_t^e\big(\bx_{t-}+c(t,\bx_{t-},\bu_t,e)\big),\,c(t,\bx_{t-},v,e)-c(t,\bx_{t-},\bu_t,e)\Big\rangle.
\end{aligned}
\]
By \eqref{eq:r}, the gradient at the state immediately after the jump under $\bu$ equals $p_{t-}+r_t(e)$. In the linear part of the cost difference, the contribution of $p_{t-}$ cancels with the compensator term. The contribution of $r_t(e)$ is included in the Hamiltonian difference.

\endgroup
The gradient and Hessian of $\Phi$ along $\bx$ give $p$ and $P$, respectively. We derive the adjoint equations and show that
\[
 D^2\VV_t^e\big(\bx_{t-}+c(t,\bx_{t-},\bu_t,e)\big)=P_{t-}+R_t(e),
\]
where $R$ is the integrand with respect to $\tn$ in the second-order adjoint equation. If the Hessian is invariant along the line segment joining the two states after the jump, $\mathcal R_t(e,v)$ reduces to the quadratic form in Tang and Li~\cite[(2.37)]{TangLi1994}. In general, the change in jump size need not vanish as the spike interval shrinks, so the full remainder is needed. Even when the quadratic form is exact, omitting $K_t$ can reverse the inequality in \eqref{eq:intro-main} (Section~\ref{subsec:prejump-counterexample}).

Sections~\ref{sec:model}--\ref{sec:identity} give the problem formulation, the random field and the variational inequality. Sections~\ref{sec:nonconvex}--\ref{sec:consequences} give the maximum principle, the adjoint equations and their consequences. Section~\ref{sec:examples} presents counterexamples and applications. Section~\ref{sec:conclusion} concludes.

\section{Admissible controls and basic assumptions}\label{sec:model}

\subsection{Predictable controls and stochastic integrals}
Write $\borel(S)$ for the Borel $\sigma$-field of $S$ and $\cP$ for the predictable $\sigma$-field of $\mathbb F$. We write $m_0=\PP\otimes\mathrm dt$ on $\cP$ and $m_J=\PP\otimes\mathrm dt\otimes\nu$ on $\cP\otimes\cE$. For processes depending on a mark $e$, predictability means $\cP\otimes\cE$-measurability. For Poisson processes and stochastic integration, see \cite{LastPenrose2017,JacodShiryaev2003}. The space $\mathcal S^2$ consists of adapted c\`adl\`ag processes $Y$ such that $\E\sup_{t\le T}|Y_t|^2<\infty$. We set $Y_{0-}=Y_0$ for c\`adl\`ag processes. The spaces $\mathcal H^2$ and $\mathcal L^2_\nu$ consist of predictable integrands with finite squared norms $\E\int_0^T|Z_t|^2\mathrm dt$ and $\E\int_0^T\int_E|Z_t(e)|^2\nu(\mathrm de)\mathrm dt$, respectively.

An admissible control is a $U$-valued predictable process $u$ such that
\begin{equation}\label{eq:admissible}
 \|u\|_p^p:=\mathop{\rm ess\,sup}_{0\le t\le T}\E|u_t|^p<\infty,
 \qquad 2\le p<\infty .
\end{equation}
We denote the set of admissible controls by $\mathcal U_{\mathrm{ad}}$. The moment condition holds automatically for bounded $U$. We use it for unbounded $U$ to integrate the spatial derivative estimates of Section~\ref{sec:field} along the controlled trajectories.
We identify controls that agree $m_0$-almost everywhere. By the compensation formula, any two such controls agree almost surely at every jump time of $N$. The control problem is to determine
\begin{equation}\label{eq:control-problem}
 \inf_{u\in\mathcal U_{\mathrm{ad}}}J(u).
\end{equation}
For each admissible control $u$, we call $(X^u,u)$ an admissible pair. An admissible control $\bar u$ is optimal if $J(\bar u)\le J(u)$ for every $u\in\mathcal U_{\mathrm{ad}}$. In this case, $\bar X=X^{\bar u}$ is called an optimal state process and $(\bar X,\bar u)$ an optimal pair.

Let $(\tau_k,e_k)$ denote the successive jump times and marks of $N$. Set $\tau_k=\infty$ if there are fewer than $k$ jumps on $(0,T]$. We use $e_k$ only on $\{\tau_k\le T\}$.

Since $\nu(E)<\infty$, outside one null set $N$ has finitely many atoms on $(0,T]\times E$ and $N(\{t\}\times E)\le1$ for every $t\in(0,T]$. For each deterministic $t$, $N(\{t\}\times E)=0$ almost surely. For a predictable integrand $H\in\mathcal L^2_\nu$, the compensated Poisson integral $M_t=\int_0^t\int_E H_s(e)\tn(\mathrm ds,\mathrm de)$ satisfies, outside one null set, simultaneously for all $t\in(0,T]$,
\begin{equation}\label{eq:predictable-jump-identity}
 \Delta M_t=\int_EH_t(e)N(\{t\},\mathrm de),
 \qquad \Delta M_{\tau_k}=H_{\tau_k}(e_k)\quad(\tau_k\le T).
\end{equation}

\subsection{Assumptions on coefficients}
\begin{assumption}\label{ass:measurability}
The coefficients $b,\sigma,f$ are jointly $\cP\otimes\borel(\R^n)\otimes\borel(U)$-measurable, and $c$ is jointly $\cP\otimes\cE\otimes\borel(\R^n)\otimes\borel(U)$-measurable. Where spatial derivatives are assumed to exist, we require them to be jointly measurable in the corresponding variables.
\end{assumption}

We use the Hilbert--Schmidt norm for matrices. We choose versions for which the exceptional sets in Assumption~\ref{ass:basic} are independent of the state and control values. Write $\|h\|_{p,\nu}=(\int_E|h(e)|^p\nu(\mathrm de))^{1/p}$ for a measurable function $h$ on $E$.

\begin{assumption}\label{ass:basic}
\begin{enumerate}[label=(\roman*),leftmargin=*]
\item The functions $b,\sigma,f$ are continuous in $(x,v)$, and $(x,v)\mapsto c(t,x,v,\cdot)$ is continuous with values in $L^2(E,\nu;\R^n)$.
\item For some $L$ and, for each $2\le p<\infty$, some $C_p$, the following inequalities hold for $x,y\in\R^n$ and $v\in U$.
\begin{equation}\label{eq:global-coeff-bound}
\medmuskip=1.8mu \thickmuskip=3mu \thinmuskip=1.35mu
\begin{gathered}
 |b(t,x,v)|+|\sigma(t,x,v)|+\|c(t,x,v,\cdot)\|_{p,\nu}
    \le C_p(1+|x|+|v|),\\[2pt]
 |b(t,x,v)-b(t,y,v)|+|\sigma(t,x,v)-\sigma(t,y,v)|
 +\|c(t,x,v,\cdot)-c(t,y,v,\cdot)\|_{2,\nu}
    \le L|x-y|.
\end{gathered}
\end{equation}

\item The terminal cost $g$ is $\F_T\otimes\borel(\R^n)$-measurable and continuous in $x$. For a constant $C$ we have
\[
 |f(t,x,v)|+|g(x)|\le C(1+|x|^2+|v|^2).
\]
\end{enumerate}
\end{assumption}
Under Assumptions~\ref{ass:measurability} and~\ref{ass:basic}, the Lipschitz condition and the isometries for the two stochastic integrals give existence and pathwise uniqueness of an adapted c\`adl\`ag solution by Picard iteration. For $2\le p<\infty$,
\[
 \E\sup_{s\le T}|X_s^u|^p\le C_p(1+|x_0|^p+\|u\|_p^p).
\]
Indeed, applying the Burkholder--Davis--Gundy inequality and the maximal inequality for compensated Poisson integrals in \eqref{eq:poisson-bdg}, the left-hand side up to time $t$ is bounded by
\[
 C_p\left(1+|x_0|^p+\int_0^t
       \big[\E|u_s|^p+\E\sup_{r\le s}|X_r^u|^p\big]\,\mathrm ds\right).
\]
For the jump integral we use both $\|c\|_{2,\nu}$ and $\|c\|_{p,\nu}$ in \eqref{eq:global-coeff-bound}. Stopping on leaving a ball, applying Gronwall's inequality and then letting the radius tend to infinity give the assertion. In particular, $J(u)$ is finite.

\section{The random cost field of an admissible control}\label{sec:field}

For diffusions, Peng~\cite[pp.~725--726]{PengField1990} fixed an optimal control and defined $W(x,t)$ as the conditional expectation of the terminal cost starting from $x$ at $t$. Its gradient and Hessian along the optimal trajectory give the first- and second-order adjoint processes. The linear backward stochastic partial differential equation (BSPDE) for $W$ is given in \cite[p.~729, (18)]{PengField1990}.

\begin{samepage}
Alia and Alia~\cite[Theorem~2.2]{AliaAlia2020} gave a stochastic Feynman--Kac representation for a linear degenerate BSPDE. For a control-independent diffusion coefficient, their Lemma~5.1 identifies two conditional expectations along the optimal trajectory, one for the remaining running cost plus the terminal cost $h(X_T)$ and the other for $X_T$. The two fields give the change in cost under a spike variation, including the contribution of $G(\E X_T)$~\cite[(5.3)--(5.5)]{AliaAlia2020}.
\par\end{samepage}

In the presence of jumps we use a triple of random fields in the sense of Chen and Tang~\cite[Definition~5.1]{ChenTang2015}. The first component represents the cost under a given control. It need not be the value function, which involves minimization over the controls. For stochastic Hamilton--Jacobi--Bellman equations, see Peng~\cite{Peng1992} for diffusions and Meng et al.~\cite{MengDongShenTang2023} for jump diffusions. For nonlocal operators and backward equations with jumps, see \cite{BarlesBuckdahnPardoux1997,Royer2006}.

\subsection{A linear backward stochastic integral partial differential equation}
We use the It\^o--Wentzell formula of Chen and Tang~\cite[Lemma~3.1, (3.5)]{ChenTang2015}. For stochastic flows with jumps, see Kunita~\cite{Kunita2019}.

Let $(\bx,\bu)$ be an admissible pair. For $(t,x)\in[0,T]\times\R^n$ and $e\in E$, set
\begin{equation}
 \begin{aligned}
 b^0(t,x)&=b(t,x,\bar u_t),&
 \sigma^{0,j}(t,x)&=\sigma^j(t,x,\bar u_t),\\
 c^0(t,x,e)&=c(t,x,\bar u_t,e),&
 f^0(t,x)&=f(t,x,\bar u_t).
 \end{aligned}
\end{equation}
Write $\sigma^0=(\sigma^{0,1},\ldots,\sigma^{0,d})$. We hold $\bu$ fixed when differentiating in $x$. We regard gradients as column vectors and write $D\phi(x)b=\ip{D\phi(x)}b$ and $D^2\phi(x)[a,b]=\ip{D^2\phi(x)a}b$.

For $\phi\in C^2(\R^n)$, $v\in U$ and $z\in\R^n$, define the operators $\mathcal L(t,x,v)$ and $\mathcal B(x,z)$ by
\begin{align}
\mathcal L(t,x,v)\phi
  &={}D\phi(x)b(t,x,v)+\tfrac12\sum_j D^2\phi(x)[\sigma^j(t,x,v),\sigma^j(t,x,v)]\notag\\
  &\quad+\int_E\mathcal B(x,c(t,x,v,e))\phi\,\nu(\mathrm de),\label{eq:generator}\\
 \mathcal B(x,z)\phi
  &={}\phi(x+z)-\phi(x)-D\phi(x)z,\label{eq:jumpgenerator}
\end{align}
where $j$ runs from $1$ to $d$. In \eqref{eq:generator} we require $\int_E|\mathcal B(x,c(t,x,v,e))\phi|\,\nu(\mathrm de)<\infty$. For sufficiently regular random fields $(\Phi,\Psi,K)$, put
\[
\begin{aligned}
 \costop{t}{x}{v}
&={}f(t,x,v)+\mathcal L(t,x,v)\Phi_{t-}+\sum_j D\Psi_t^j(x)\sigma^j(t,x,v)\\
 &\quad+\int_E[K_t(x+c(t,x,v,e),e)-K_t(x,e)]\,\nu(\mathrm de).
\end{aligned}
\]
Here $\Phi_{t-}$ denotes the left limit of $\Phi$. The predictable integrands $\Psi$ and $K$ need not have left limits. The two jump terms in $\mathcal G$ combine to give the integrand $\jumpop{t}{x}{c(t,x,v,e)}{e}$, where
\[
 \jumpop{t}{x}{z}{e}=\mathcal B(x,z)\Phi_{t-}+K_t(x+z,e)-K_t(x,e).
\]
Consider the linear backward stochastic integral partial differential equation (BSIPDE)
\begin{equation}\label{eq:field}
\medmuskip=2mu \thickmuskip=3mu \thinmuskip=2mu
\left\{\begin{aligned}
 \mathrm d\Phi_t(x)&=-\costop{t}{x}{\bu_t}\dt
        +\sum_j\Psi_t^j(x)\mathrm dW_t^j
        +\int_E K_t(x,e)\tn(\mathrm dt,\mathrm de),\\
 \Phi_T(x)&=g(x).
\end{aligned}\right.
\end{equation}
If $a$ is the matrix of coefficients of the second derivatives of $\Phi$ in \eqref{eq:field}, then
\[
 a=\tfrac12\sigma^0(\sigma^0)^\top,\qquad
 2a-\sigma^0(\sigma^0)^\top=0.
\]
Thus \eqref{eq:field} is a degenerate linear BSIPDE even when $\sigma^0(\sigma^0)^\top$ is uniformly positive definite.

For $R>0$, let $B_R$ be the closed ball of radius $R$ centered at the origin. For an admissible control $u$, define
\begin{align}
 B_t^{u,j}&=\Psi_t^j(X_{t-}^u)+D\Phi_{t-}(X_{t-}^u)\sigma^j(t,X_{t-}^u,u_t),\label{eq:eval-B}\\
 J_t^u(e)&=\Phi_{t-}\big(X_{t-}^u+c(t,X_{t-}^u,u_t,e)\big)-\Phi_{t-}(X_{t-}^u)\notag\\
          &\quad+K_t\big(X_{t-}^u+c(t,X_{t-}^u,u_t,e),e\big).\label{eq:eval-J}
\end{align}

For $(t,x)\in[0,T]\times\R^n$, let $X^{t,x;\bu}$ be the solution of \eqref{eq:state} on $[t,T]$ with $X_t^{t,x;\bu}=x$ and control $\bu$. In Proposition~\ref{prop:classical-jump-construct} below, we construct a solution $(\Phi,\Psi,K)$ of the BSIPDE~\eqref{eq:field}. Its first component $\Phi_t(x)$ represents the conditional expected cost over $[t,T]$ under $\bu$ starting from $x$ at time $t$ and is given by
\begin{equation}\label{eq:continuation}
 \Phi_t(x)=\E\left[g(X_T^{t,x;\bu})+
       \int_t^T f^0(s,X_{s-}^{t,x;\bu})\,\mathrm ds\,\middle|\,\F_t\right].
\end{equation}
In particular, the cost functional $J$ defined in \eqref{eq:cost} satisfies $J(\bu)=\E[\Phi_0(x_0)]$.

\subsection{Construction of the random field by the inverse stochastic flow}\label{subsec:classical-jump}
We shall apply Theorem~5.2 of Chen and Tang~\cite{ChenTang2015} to the coefficients evaluated at $\bu$.

\begin{assumption}\label{ass:classical-jump}
\begin{enumerate}[label=(\roman*),leftmargin=*]
\item For an integer $k>n/2+5$, the coefficients $b^0,\sigma^{0,j},f^0,c^0$ are $C^{k+1}$ in $x$ and have jointly measurable derivatives with respect to $\cP\otimes\borel(\R^n)$ for $b^0,\sigma^{0,j},f^0$ and $\cP\otimes\cE\otimes\borel(\R^n)$ for $c^0$. The terminal cost $g$ has a $C^{k+1}$ version in $x$ with jointly $\F_T\otimes\borel(\R^n)$-measurable derivatives. Here, derivatives include those of order zero. There is a deterministic constant $L_*<\infty$ such that
\[
 \begin{aligned}
 &\sup_{x\in\R^n}\sum_{|\alpha|\le k+1}
  \left(|D_x^\alpha b^0(t,x)|+\sum_j|D_x^\alpha\sigma^{0,j}(t,x)|
                  +|D_x^\alpha f^0(t,x)|\right)\le L_*,\\
& \sup_{x\in\R^n}\sum_{|\alpha|\le k+1}|D_x^\alpha c^0(t,x,e)|\le L_*, \qquad 
 \sup_{x\in\R^n}\sum_{|\alpha|\le k+1}|D_x^\alpha g(x)|\le L_*.
 \end{aligned}
\]
The first, second and third inequalities hold for every $(t,\omega)$, every $(t,\omega,e)$ and every $\omega$, respectively, for the chosen versions. As maps into $C_b^{k+1}(\R^n)$ with norm $\|h\|_{C_b^{k+1}}=\sum_{|\alpha|\le k+1}\|D^\alpha h\|_\infty$, $f^0$ and $g$ are strongly measurable with respect to $\cP$ and $\F_T$, respectively.
\item For every $(t,\omega,e)\in[0,T]\times\Omega\times E$, the map
\[
 \varphi_{t,e}\colon x\longmapsto x+c^0(t,x,e)
\]
is a homeomorphism of $\R^n$, and its inverse $\varphi_{t,e}^{-1}$ is uniformly Lipschitz continuous and of uniformly linear growth with respect to $x$. Moreover, the determinant of the Jacobian matrix $I+D_xc^0(t,x,e)$ is bounded below by a positive constant, uniformly in $(t,\omega,e,x)$.
\end{enumerate}
\end{assumption}

\begingroup\begin{remark}\label{rem:field-regularity}
\leavevmode The It\^o--Wentzell formula for $\Phi_t(X_t^u)$ requires two continuous spatial derivatives of $\Phi$, one of $\Psi$ and continuity of $K$, together with suitable integrability. Applying it to $D^2\Phi_t(\bx_t)$ requires two more derivatives of each field. In Proposition~\ref{prop:local-moments} we use the Sobolev embedding $W^{k-1,2}_{\mathrm{loc}}(\R^n)\hookrightarrow C^4(\R^n)$, which holds since $k-1>n/2+4$ by Assumption~\ref{ass:classical-jump}. It would be interesting to adapt the arguments of Du, Tang and Zhang~\cite{DuTangZhang2013} to weaken these assumptions for systems with jumps.
\end{remark}\endgroup

The next result follows from Theorem~5.2 of Chen and Tang~\cite{ChenTang2015} and the flow property.

\begin{proposition}\label{prop:classical-jump-construct}
Let Assumptions~\ref{ass:measurability}, \ref{ass:basic} and~\ref{ass:classical-jump} be satisfied. Then the BSIPDE~\eqref{eq:field} admits an adapted classical solution $(\Phi,\Psi,K)$ satisfying \eqref{eq:continuation}. Moreover, the following assertions hold.
\begin{enumerate}[label=(\roman*),leftmargin=*,nosep]
\item For each $x\in\R^n$, $\Phi_\cdot(x)$ is an adapted c\`adl\`ag process. Almost surely, $\Phi_t(\cdot)$ is twice continuously differentiable for every $t\in[0,T]$.
\item For each $x\in\R^n$, $\Psi_\cdot(x)$ is predictable, and $\Psi_t(\cdot)$ is continuously differentiable $m_0$-almost everywhere.
\item For each $x\in\R^n$, $K_\cdot(x,\cdot)$ is $\cP\otimes\cE$-measurable, and $K_t(\cdot,e)$ is continuous $m_J$-almost everywhere.
\end{enumerate}
For every $R>0$, almost surely,
\begin{equation}\label{eq:classical-local-bounds}
 \begin{aligned}
 &\sup_{t\le T}\|\Phi_t\|_{C^2(B_R)}<\infty,\\
 &\int_0^T\sum_j\|\Psi_t^j\|_{C^1(B_R)}^2\dt
   +\int_0^T\int_E\|K_t(\cdot,e)\|_{C^0(B_R)}^2\nu(\mathrm de)\dt<\infty.
 \end{aligned}
\end{equation}
Furthermore, $\sup_{(t,x)\in[0,T]\times\R^n}|\Phi_t(x)|\le (1+T)L_*$ almost surely.
\end{proposition}
\begin{proof}
We apply Theorems~3.8 and~5.2 of Chen and Tang~\cite{ChenTang2015} to $b^0,\sigma^0,c^0$, with terminal condition $g$ and generator $\widehat f(t,x,r,z,h)=f^0(t,x)$. Assumption~\ref{ass:classical-jump} implies their conditions $(\mathrm C1)$--$(\mathrm C4)$ with $(\mathrm C2)_{k+1}$ and the bounds in their Theorem~3.8. Part~(i) gives $(\mathrm C5)_{k+1}$, and the coefficients in $(\mathrm C6)$ vanish since $D_z\widehat f=D_h\widehat f=0$. By their Definition~5.1 and Theorem~5.2, we obtain (i)--(iii) and \eqref{eq:classical-local-bounds}.

Let $F_t(y)=X_t^{0,y;\bu}$, $\eta_t=F_t^{-1}$ and $\ell_t(y)=f^0(t,F_{t-}(y))$. For each $y$, consider the BSDE
\begin{equation}\label{eq:classical-flow-bsde}
\left\{\begin{aligned}
 \mathrm dY_t(y)&=-\ell_t(y)\dt+\sum_jZ_t^j(y)\mathrm dW_t^j
              +\int_E\rho_t(y,e)\tn(\mathrm dt,\mathrm de),\\
 Y_T(y)&=g(F_T(y)).
\end{aligned}\right.
\end{equation}
By \cite[(5.8)]{ChenTang2015}, an adapted classical solution of \eqref{eq:field} is given by
\begin{align}
 \Phi_t(x)&=Y_t(\eta_t(x)),\label{eq:CT-formula1}\\
 \Psi_t^j(x)&=Z_t^j(\eta_{t-}(x))-D\Phi_{t-}(x)\sigma^{0,j}(t,x),\label{eq:CT-formula2}\\
 K_t(x,e)&=\Phi_{t-}(\varphi_{t,e}^{-1}(x))-\Phi_{t-}(x)
       +\rho_t(\eta_{t-}(\varphi_{t,e}^{-1}(x)),e).\label{eq:CT-formula3}
\end{align}
At a jump time $t$ with mark $e$, $F_t=\varphi_{t,e}\circ F_{t-}$. Hence $\eta_t=\eta_{t-}\circ\varphi_{t,e}^{-1}$. Substituting this identity in $\Phi_t(x)=Y_t(\eta_t(x))$ and using $\Delta Y_t(y)=\rho_t(y,e)$ gives \eqref{eq:CT-formula3}. Combining the drift correction in \cite[(1.2)]{ChenTang2015} with the jump integral against $\nu$ in their equation~(5.7) gives \eqref{eq:generator}--\eqref{eq:field}.

It remains to verify \eqref{eq:continuation}. Fix $(t,x)\in[0,T]\times\R^n$. By \eqref{eq:classical-flow-bsde}, for each $y\in\R^n$,
\[
 Y_t(y)=\E\left[g(F_T(y))+\int_t^T f^0(s,F_{s-}(y))\,\mathrm ds\,\middle|\,\F_t\right].
\]
By the flow property~\cite[Lemma~2.1(iii)]{ChenTang2015} and spatial continuity, almost surely,
\[
 F_s(\eta_t(x))=X_s^{t,x;\bu},\qquad t\le s\le T.
\]
Since $\eta_t(x)$ is $\F_t$-measurable, choose simple $\F_t$-measurable random variables $\xi_m\to\eta_t(x)$ almost surely. The conditional expectation identity holds for $y=\xi_m$ by conditioning on each event in the defining partition. Spatial continuity of $Y_t$ and the flow, the bounds in Assumption~\ref{ass:classical-jump}(i) and conditional dominated convergence allow us to pass to the limit. Thus \eqref{eq:CT-formula1} yields \eqref{eq:continuation}. The bound on $\Phi$ now follows on a countable dense set of times and states, and extends to all $(t,x)$ by right continuity in time, spatial continuity and the terminal condition.
\end{proof}

\subsection{Moment estimates for \texorpdfstring{$(\Phi,\Psi,K)$}{(Phi, Psi, K)} and their spatial derivatives}\label{subsec:local-moments}
We estimate the solution of \eqref{eq:field} and its spatial derivatives up to order four for $\Phi$ and order three for $\Psi$ and $K$. To apply the It\^o--Wentzell formula along controlled trajectories, we keep track of the dependence of these estimates on the radius of the ball.

For $R\ge1$, define
\begin{equation}\label{eq:local-field-norm}
 \begin{aligned}
 \mathcal A_R={}&\sup_{t\le T}\|\Phi_t\|_{C^4(B_R)}\\
 &+\left[\int_0^T\left(\sum_j\|\Psi_t^j\|_{C^3(B_R)}^2
       +\int_E\|K_t(\cdot,e)\|_{C^3(B_R)}^2\nu(\mathrm de)\right)\dt\right]^{1/2}.
 \end{aligned}
\end{equation}
We take spatial norms on closed balls. The constants below may depend on the bounds in Assumption~\ref{ass:classical-jump}, $n,d,k,T$ and $\nu(E)$.

\begin{proposition}\label{prop:local-moments}
Let Assumptions~\ref{ass:measurability}, \ref{ass:basic} and~\ref{ass:classical-jump} be satisfied. The solution in Proposition~\ref{prop:classical-jump-construct} admits versions such that $\Phi$ has c\`adl\`ag paths in $C^4(B_R)$ for every $R$. The fields $\Psi$ and $K$ and their spatial derivatives through order three are jointly measurable with respect to $\cP\otimes\borel(\R^n)$ and $\cP\otimes\cE\otimes\borel(\R^n)$, respectively. The spatial $C^3$ regularity holds outside $m_0$- and $m_J$-null sets, respectively, independent of the spatial point and the radius. Let $a_*=n+41$. There is a nonnegative random variable $\mathcal W$ such that
\begin{equation}\label{eq:local-polynomial-bound}
 \mathcal A_R\le\mathcal W(1+R)^{a_*}\quad\text{for all }R\ge1\ \text{a.s.},
 \qquad \E\mathcal W^p<\infty\quad(2\le p<\infty).
\end{equation}
In particular, $\E\mathcal A_R^p\le C_p(1+R)^{a_*p}$ for every finite $p\ge2$.
\end{proposition}
\begin{proof}
Let $F,\eta,Y,Z,\rho$ be as in \eqref{eq:classical-flow-bsde}--\eqref{eq:CT-formula3}, with $\bu$ fixed. We use the $C^k$ stochastic flow of Chen and Tang~\cite[Theorem~3.8]{ChenTang2015} and the versions of $Y,Z,\rho$ in their Theorems~4.3 and~4.5. We may take $j=4$ in the latter. Set $s_*=k-1$, so that $s_*>n/2+4$.

\emph{Derivatives of the stochastic flow and the inverse Jacobian matrix.}
Put $J_t(y)=DF_t(y)$ and $H_t(y)=(J_t(y))^{-1}$. Along $F(y)$, write
\[
 \begin{aligned}
 a_t^0&=Db^0(t,F_{t-}(y)),&
 a_t^j&=D\sigma^{0,j}(t,F_{t-}(y)),\\
 d_t(e)&=Dc^0(t,F_{t-}(y),e),& V_t(e)&=(I+d_t(e))^{-1}.
 \end{aligned}
\]
The cofactor formula and Assumption~\ref{ass:classical-jump} give
\[
 |V_t(e)|\le C,\qquad
 \sup_x|D^r\varphi_{t,e}^{-1}(x)|\le C_r\quad(1\le r\le k+1).
\]
The inverse derivative bounds follow recursively from $\varphi\circ\varphi^{-1}=\mathrm{id}$. For fixed $y$, consider the following linear SDEs with $J_0=H_0=I$,
\begin{align*}
 \mathrm dJ_t={}&a_t^0J_{t-}\dt+\sum_j a_t^jJ_{t-}\mathrm dW_t^j
                  +\int_Ed_t(e)J_{t-}\tn(\mathrm dt,\mathrm de),\\
 \mathrm dH_t={}&H_{t-}\left[-a_t^0+\sum_j(a_t^j)^2
                 +\int_E(V_t(e)-I+d_t(e))\nu(\mathrm de)\right]\dt\\
 &-\sum_jH_{t-}a_t^j\mathrm dW_t^j
                 +\int_EH_{t-}(V_t(e)-I)\tn(\mathrm dt,\mathrm de).
\end{align*}
The first is the variational equation for $DF$. To identify the solution of the second, apply the product formula to $HJ$. At a jump $J_t=(I+d_t(e))J_{t-}$ and $H_t=H_{t-}V_t(e)$. For each $j$, the corresponding continuous covariation term in the product formula is $-H_{t-}(a_t^j)^2J_{t-}\dt$, and the jump correction satisfies
\[
 (V_t(e)-I+d_t(e))+(V_t(e)-I)d_t(e)
       =V_t(e)(I+d_t(e))-I=0.
\]
Thus $\mathrm d(HJ)=0$ and $H_tJ_t=I$. By localization, the Burkholder--Davis--Gundy inequality, \eqref{eq:poisson-bdg} and Gronwall's inequality, we have
\[
 \sup_y\E\sup_{t\le T}(|J_t(y)|^p+|H_t(y)|^p)\le C_p,
 \qquad p\ge2.
\]
For $2\le r\le s_*+1$, the variational equation for $D^rF$ is linear, with forcing terms
\[
 D^qh(t,F_{t-})[D^{r_1}F_{t-},\ldots,D^{r_q}F_{t-}],\quad
 q\ge2,\quad \sum_i r_i=r,\quad r_i<r,
\]
where $h=b^0,\sigma^{0,j},c^0$. H\"older's inequality bounds each product in $L^p$ by the $L^{pq}$ norms of the lower derivatives. More precisely, set $B_{r,p}(t,y)=\E\sup_{s\le t}|D^rF_s(y)|^p$. Since $D^rF_0=0$ for $r\ge2$, the maximal inequalities and the finite intensity give
\[
 B_{r,p}(t,y)\le C_{r,p}\int_0^t\left[
 B_{r,p}(s,y)+
 \sum_{q=2}^r\ \sum_{\substack{r_1+\cdots+r_q=r\\r_i\ge1}}
 \prod_{i=1}^q B_{r_i,pq}(s,y)^{1/q}\right]\mathrm ds .
\]
To justify differentiation, first solve the linear equations successively. At order one the difference quotient of $F$ satisfies a linear equation with averaged first derivatives as coefficients. These converge to the coefficients of the $J$ equation in every finite $L^p$ by the Lipschitz estimate for $F$ in its initial state. At order $r\ge2$, take a difference quotient of the equation of order $r-1$. Its leading coefficient is bounded, and all forcing terms involve only coefficient derivatives, lower flow derivatives and difference quotients of $D^jF$ with $0\le j\le r-2$. By induction, the mean value formula and H\"older's inequality, these terms converge in $L^p(m_0)$ or $L^p(m_J)$, as appropriate, using coefficient derivatives through order $r+1$. Applying the same maximal inequalities and Gronwall's inequality to the difference from the candidate solution gives convergence in $\E\sup_{t\le T}|\cdot|^p$. At each fixed time the limit agrees with the spatial derivative of the $C^k$ flow.

At each step the products in the bound for $B_{r,p}$ are uniformly bounded by induction for all finite moments. Gronwall's inequality gives $\sup_y B_{r,p}(T,y)<\infty$. Differentiating $H=(DF)^{-1}$ gives
\[
 DH=-H(D^2F)H,\qquad
 |D^rH|\le C_r\sum_{q=1}^r\sum_{\substack{j_1+\cdots+j_q=r\\j_i\ge1}}
 |H|^{q+1}\prod_{i=1}^q|D^{j_i+1}F|.
\]
For the spatial derivatives we initially take time suprema over $([0,T]\cap\mathbb Q)\cup\{T\}$. Since the state coefficients are bounded, $\sup_y\E\sup_{t\le T}|F_t(y)-y|^p<\infty$. Combining this with the preceding estimates and H\"older's inequality gives
\begin{equation}\label{eq:forward-uniform-moments}
 \sup_y\E\sup_{t\le T}\left[
 |F_t(y)-y|^p+\sum_{r=1}^{s_*+1}|D^rF_t(y)|^p
                         +\sum_{r=0}^{s_*}|D^rH_t(y)|^p\right]\le C_p.
\end{equation}
Only derivatives of $F$ through order $s_*+1=k$ occur here.

\emph{Estimates for the inverse flow.}
Let $Q_\ell=\ell+[-1,1]^n$ and $Q_\ell^+=\ell+[-2,2]^n$, $\ell\in\mathbb Z^n$, and put
\[
 \Delta_\ell=\sup_{t\le T}\|F_t-\mathrm{id}\|_{C^0(Q_\ell)},\qquad
 \Lambda_\ell=\sup_{t\le T}\left(\sum_{r=1}^4\|D^rF_t\|_{C^0(Q_\ell)}
                                      +\|H_t\|_{C^0(Q_\ell)}\right).
\]
For $0\le r\le4$ and a spatially smooth field $h$, local Sobolev embedding \cite{Brezis2011} on these translates yields
\begin{equation}\label{field-spatial-sup}
 \begin{aligned}
 \sup_{t\le T}\|h_t\|_{C^r(Q_\ell)}^2
 &\le C\sum_{|\alpha|\le s_*}\int_{Q_\ell^+}
                       \sup_{t\le T}|D^\alpha h_t(y)|^2\,\mathrm dy,\\
 \E\sup_{t\le T}\|h_t\|_{C^r(Q_\ell)}^p
 &\le C_p\sum_{|\alpha|\le s_*}\int_{Q_\ell^+}
                       \E\sup_{t\le T}|D^\alpha h_t(y)|^p\,\mathrm dy.
 \end{aligned}
\end{equation}
The second inequality follows from Jensen's inequality since all cubes have the same volume. Apply it to $h=F-\mathrm{id}$ with $r=4$ and to $h=H$ with $r=0$. Since $DF=D(F-\mathrm{id})+I$, \eqref{eq:forward-uniform-moments} gives
\[
 \sup_\ell\E(\Delta_\ell^p+\Lambda_\ell^p)\le C_p.
\]
The same Sobolev estimate with $0<\gamma<\min\{1,s_*-4-n/2\}$ gives uniform spatial $\gamma$-H\"older bounds on each cube for $F,DF,\ldots,D^4F,H$ at these countably many times. At rational spatial points the variational equations give versions with c\`adl\`ag paths that agree with the spatial derivatives and $H$ at the countably many times above. Finite nets of rational points therefore give locally uniform right limits and left limits. The right limits agree with $F$ by \cite[Lemma~2.1]{ChenTang2015}, with its derivatives by uniform convergence of the derivatives, and with $H$ by $HDF=I$. Thus the bounds hold for all times on a common event of probability one. The same argument identifies the left limits of the derivatives with the derivatives of $F_{t-}$.

Define
\[
 \mathcal D=\sup_\ell\frac{\Delta_\ell}{(1+|\ell|)^{1/2}},\qquad
 \Lambda_*=\sup_\ell\frac{\Lambda_\ell}{1+|\ell|}.
\]
For any $q>2n$,
\[
 \E\mathcal D^q\le C_q\sum_\ell(1+|\ell|)^{-q/2}<\infty,
 \qquad
 \E\Lambda_*^q\le C_q\sum_\ell(1+|\ell|)^{-q}<\infty.
\]
Taking arbitrarily large $q$ shows that both variables have every finite moment. The cube cover gives, simultaneously in $(t,y)$,
\[
 |F_t(y)-y|\le C\mathcal D(1+|y|)^{1/2},\qquad
 \sum_{r=1}^4|D^rF_t(y)|+|H_t(y)|\le C\Lambda_*(1+|y|).
\]
If $|F_t(y)|\le R$, then Young's inequality yields
\[
 |y|\le R+C\mathcal D(1+|y|)^{1/2}
       \le R+\tfrac12(1+|y|)+C\mathcal D^2.
\]
Thus, with $\mathcal Q_R=C(1+R+\mathcal D^2)$ and a sufficiently large deterministic $C$,
\begin{equation}\label{eq:inverse-radius}
 \sup_{t\le T,\,|x|\le R}|\eta_t(x)|\le\mathcal Q_R,
 \qquad \E\mathcal Q_R^p\le C_p(1+R)^p.
\end{equation}
Let $\Pi_r$ denote the partitions of $\{1,\ldots,r\}$. Differentiating $F_t\circ\eta_t=\mathrm{id}$ gives $D\eta=H\circ\eta$ and, for $2\le r\le4$,
\[
 D^r\eta[h_1,\ldots,h_r]
 =-(H\circ\eta)\sum_{\substack{\pi\in\Pi_r\\|\pi|\ge2}}
 (D^{|\pi|}F\circ\eta)
       \big[D^{|B|}\eta[h_i:i\in B]:B\in\pi\big].
\]
Each block $B$ contains fewer than $r$ elements. Suppose inductively that $|D^j\eta|$ is bounded on $B_R$ by a constant times $(1+\Lambda_*(1+\mathcal Q_R))^{3j-2}$ for $1\le j<r$. The two factors $H\circ\eta$ and $D^{|\pi|}F\circ\eta$ each contribute at most one power. Hence for $q=|\pi|\ge2$ the exponent is at most
\[
 2+\sum_{B\in\pi}(3|B|-2)=3r-2q+2\le3r-2.
\]
In particular, for
\[
 \mathcal T_R=1+\sup_{t\le T}\sum_{r=1}^4\|D^r\eta_t\|_{C^0(B_R)},
\]
the first four derivatives of the inverse flow are bounded by constants times powers $1,4,7,10$ of $1+\Lambda_*(1+\mathcal Q_R)$, respectively. Thus, with $\beta_*=10$,
\begin{equation}\label{eq:inverse-derivative-envelope}
 \mathcal T_R\le C(1+\Lambda_*)^{\beta_*}(1+\mathcal Q_R)^{\beta_*}.
\end{equation}
The jump relation holds simultaneously in $y$ by continuity, first taking $y\in\mathbb Q^n$. At a jump with mark $e$, $F_{t-}=\varphi_{t,e}^{-1}\circ F_t$ and otherwise $F_{t-}=F_t$. Thus $F_{t-}$ is a diffeomorphism, with $(DF_{t-})^{-1}=H_{t-}$. The preceding bounds on $F$ and $H$ pass to their left limits, so the same radius and derivative bounds apply to $F_{t-}^{-1}$.

To prove that $\eta$ has c\`adl\`ag paths in $C^4(B_R)$, fix $R'>\mathcal Q_R$. As $s\downarrow t$, $F_s\to F_t$ uniformly on $B_{R'}$, so $F_s(\eta_t(B_R))\subset B_{R+1}$ for $s$ sufficiently close to $t$. Applying the mean value theorem to $\eta_s$ gives
\begin{equation}\label{field-inverse-continuity}
 \|\eta_s-\eta_t\|_{C^0(B_R)}
 \le\mathcal T_{R+1}\|F_s-F_t\|_{C^0(B_{R'})}\longrightarrow0.
\end{equation}
For $s\uparrow t$ the same argument applies with $F_{t-}$ and $F_{t-}^{-1}$ in place of $F_t$ and $\eta_t$. Substitution in the formulas for $D^r\eta_s$ and induction on $r\le4$ give convergence in $C^4(B_R)$ from both sides, with right limit $\eta_t$ and left limit $\eta_{t-}=F_{t-}^{-1}$. For fixed $(t,x)$, $\eta_t(x)$ is $\F_t$-measurable, being the limit of the first points $z$ in a fixed enumeration of $\mathbb Q^n$ satisfying $|F_t(z)-x|<1/m$ as $m\to\infty$. Thus $\mathcal T_R$ is measurable by spatial difference quotients and countable dense sets in time and space.

\emph{Estimates for the solution of the BSDE with parameter $y$.}
Applying \cite[Theorem~4.3, (4.12)]{ChenTang2015} at index $s_*+1=k$ gives, for $|\alpha|\le s_*$ and $p\ge2$,
\begin{equation}\label{eq:parameter-high-moments}
 \begin{aligned}
 \sup_y\E\Bigg[&\sup_{t\le T}|D^\alpha Y_t(y)|^p\\
 &+\left(\int_0^T\left[\sum_j|D^\alpha Z_t^j(y)|^2
             +\int_E|D^\alpha\rho_t(y,e)|^2\nu(\mathrm de)\right]\dt\right)^{p/2}
 \Bigg]\le C_p.
 \end{aligned}
\end{equation}

For $|\alpha|\le4$, Theorem~4.3 of \cite{ChenTang2015} gives almost sure continuity of $y\mapsto D^\alpha Y_\cdot(y)$ in the supremum norm on c\`adl\`ag paths. On each integer-radius ball $B_R$, uniform continuity gives, for any $\delta>0$, a finite set $\{y_i\}\subset B_R$ such that for all $s,t$,
\[
 \|D^\alpha Y_s-D^\alpha Y_t\|_{C^0(B_R)}
 \le 2\delta+\max_i|D^\alpha Y_s(y_i)-D^\alpha Y_t(y_i)|.
\]
Right continuity and the Cauchy criterion for left limits at these points, followed by $\delta\downarrow0$, show that $Y$ has c\`adl\`ag paths in $C^4(B_R)$ by completeness.

We next justify the use of Sobolev embedding for the predictable versions of $\rho$ and $Z$. Write $U_\ell=\operatorname{int}Q_\ell^+$. By \cite[Theorem~4.3]{ChenTang2015}, for almost every $\omega$, $y\mapsto\rho_\cdot(y,\cdot)$ is $C^{s_*}$ with values in $L^2([0,T]\times E,\mathrm dt\,\nu(\mathrm de))$. Its derivatives are continuous in $L^2(m_J)$ as well. Indeed, along any convergent sequence of parameters, the squared norms of the differences converge almost surely to zero and are uniformly integrable by \eqref{eq:parameter-high-moments} with $p=4$. The fundamental theorem of calculus along line segments thus gives the same derivatives in $L^2(m_J)$.

On each $U_\ell$ these continuous $L^2(m_J)$-valued maps have jointly measurable representatives by the identification of $L^2(U_\ell;L^2(m_J))$ with the corresponding product $L^2$ space. For $|\alpha|\le s_*$ and $\chi\in C_c^\infty(U_\ell)$, integration by parts gives in $L^2(m_J)$
\[
 \int_{U_\ell}\rho_t(y,e)D^\alpha\chi(y)\,\mathrm dy
 =(-1)^{|\alpha|}\int_{U_\ell}D^\alpha\rho_t(y,e)\chi(y)\,\mathrm dy.
\]
Use a countable dense family of test functions in $W^{s_*,2}_0(U_\ell)$ and apply Fubini's theorem and \eqref{eq:parameter-high-moments}. Outside one $m_J$-null set, the displayed identities extend to all test functions on every $U_\ell$, and $\rho_t(\cdot,e)\in W^{s_*,2}(U_\ell)$ with the indicated weak derivatives. The regular version in \cite[Theorem~4.5]{ChenTang2015} is spatially continuous and predictable for each $y$, hence jointly measurable. It agrees with the Sobolev representative almost everywhere in $y$ by Fubini, hence everywhere by continuity. This argument uses only countably many cubes, so the exceptional set is independent of $y$, even for random arguments. Spatial derivatives through order three are jointly measurable by difference quotients. The same argument with $m_0$ applies to $Z$.

Let
\[
 \mathfrak Z_\ell=\sup_{t\le T}\|Y_t\|_{C^4(Q_\ell)}
 +\left(\int_0^T\left[\sum_j\|Z_t^j\|_{C^3(Q_\ell)}^2
       +\int_E\|\rho_t(\cdot,e)\|_{C^3(Q_\ell)}^2\nu(\mathrm de)\right]\dt\right)^{1/2}.
\]
For these representatives, Sobolev embedding followed by integration with respect to $\nu$ gives, $m_0$-almost everywhere,
\begin{equation}\label{eq:rho-sobolev-fubini}
 \int_E\|\rho_t(\cdot,e)\|_{C^3(Q_\ell)}^2\nu(\mathrm de)
 \le C\sum_{|\alpha|\le s_*}\int_{Q_\ell^+}\int_E
           |D^\alpha\rho_t(y,e)|^2\nu(\mathrm de)\,\mathrm dy.
\end{equation}
Consequently, Jensen's inequality on the fixed-volume cube and \eqref{eq:parameter-high-moments} yield, for every $p\ge2$,
\begin{equation}\label{eq:rho-local-moments}
 \begin{aligned}
 &\E\left(\int_0^T\int_E\|\rho_t(\cdot,e)\|_{C^3(Q_\ell)}^2
                         \nu(\mathrm de)\dt\right)^{p/2}\\
 &\quad\le C_p\sum_{|\alpha|\le s_*}\int_{Q_\ell^+}
   \E\left(\int_0^T\int_E|D^\alpha\rho_t(y,e)|^2
                         \nu(\mathrm de)\dt\right)^{p/2}\mathrm dy
 \le C_p.
 \end{aligned}
\end{equation}
The same argument applies to $Z$. For $Y$, use \eqref{field-spatial-sup} with $r=4$. Hence
\[
 \sup_\ell\E\mathfrak Z_\ell^p\le C_p.
\]
With $w_\ell=(1+|\ell|)^{-2n-2}$, put
\[
 \mathfrak Z_*=\left(\sum_\ell w_\ell\mathfrak Z_\ell^2\right)^{1/2}.
\]
Minkowski's inequality gives
\[
 (\E\mathfrak Z_*^p)^{2/p}
 \le\sum_\ell w_\ell(\E\mathfrak Z_\ell^p)^{2/p}<\infty.
\]
For any real $r\ge1$, the cubes meeting $B_r$ have $|\ell|\le C(1+r)$. Since the square of a spatial supremum over a finite cover is bounded by the sum of the squared suprema, we obtain the pathwise estimate
\begin{equation}\label{eq:parameter-polynomial-envelope}
 \begin{aligned}
 &\sup_{t\le T}\|Y_t\|_{C^4(B_r)}\\
 &\quad+\left(\int_0^T\left[\sum_j\|Z_t^j\|_{C^3(B_r)}^2
       +\int_E\|\rho_t(\cdot,e)\|_{C^3(B_r)}^2\nu(\mathrm de)\right]\dt\right)^{1/2}
 \le C\mathfrak Z_*(1+r)^{n+1}.
 \end{aligned}
\end{equation}
Indeed, on these cubes $w_\ell^{-1}\le C(1+r)^{2n+2}$. Taking integer radii first and using $1+\lceil r\rceil\le2(1+r)$ gives \eqref{eq:parameter-polynomial-envelope} simultaneously for all $r\ge1$. It therefore holds at the random radius $\mathcal Q_{R+M}$ for any fixed $M\ge0$.

\emph{Composition with the inverse flow.}
By \eqref{eq:inverse-radius}, the images of $B_R$ under $\eta_t$ and $\eta_{t-}$ lie in a common ball of integer radius, chosen pathwise. The chain rule and uniform continuity of the limiting derivatives on this ball show that $\Phi_t=Y_t\circ\eta_t$ has c\`adl\`ag paths in $C^4(B_R)$, with $\Phi_{t-}=Y_{t-}\circ\eta_{t-}$ for $t>0$.

The same rational approximation as for $\eta_t$ gives joint $\cP\otimes\cE\otimes\borel(\R^n)$-measurability of $\varphi_{t,e}^{-1}(x)$. Since $\eta_{t-}$ and $\Phi_{t-}$ are predictable and spatially continuous,
\[
 (t,\omega,e,x)\longmapsto
 \rho_t\big(\eta_{t-}(\varphi_{t,e}^{-1}(x)),e\big)
\]
is jointly measurable with respect to the same $\sigma$-field and spatially $C^3$ outside a single $m_J$-null set. The corresponding assertion for $Z_t^j(\eta_{t-}(x))$ holds with $m_0$. Thus \eqref{eq:CT-formula2}--\eqref{eq:CT-formula3} and spatial difference quotients give the asserted versions of $\Psi,K$ and their derivatives. For the union $A$ of the predictable $m_J$-null sets used here, $\E\int_0^T\int_E\one_A N(\mathrm dt,\mathrm de)=m_J(A)=0$, so almost surely no atom of $N$ lies in $A$.

For a spatially smooth scalar field $h$, the chain rule gives, for $1\le r\le4$,
\[
 D^r(h\circ\eta)[h_1,\ldots,h_r]
 =\sum_{\pi\in\Pi_r}(D^{|\pi|}h\circ\eta)
      \big[D^{|B|}\eta[h_i:i\in B]:B\in\pi\big].
\]
Each term contains at most four factors involving derivatives of $\eta$. Thus, for $0\le r\le4$,
\[
 \|h\circ\eta_t\|_{C^r(B_R)}
       \le C\mathcal T_R^4\|h\|_{C^r(B_{\mathcal Q_R})}.
\]
This estimate also holds for $\eta_{t-}$. Let $M=L_*$. Since $|c^0|\le M$, we have $|\varphi_{t,e}^{-1}(x)-x|\le M$. Using the uniform bounds on the derivatives of $\varphi^{-1}$ and \eqref{eq:CT-formula1}--\eqref{eq:CT-formula3}, the product rule gives
\begin{equation}\label{eq:composition-polynomial-envelope}
 \mathcal A_R\le C\mathcal T_{R+M}^4\mathfrak Z_*(1+\mathcal Q_{R+M})^{n+1}.
\end{equation}
Indeed, three derivatives of $D\Phi_{t-}\,\sigma^{0,j}$ require at most four derivatives of $\Phi_{t-}$. For $K$, the two terms involving $\Phi_{t-}$ are bounded in $L^2(\mathrm dt\,\nu(\mathrm de);C^3(B_R))$ by $C\sqrt{T\nu(E)}\sup_t\|\Phi_t\|_{C^3(B_{R+M})}$. The remaining term is controlled by the $\rho$ estimate in \eqref{eq:parameter-polynomial-envelope} at $r=\mathcal Q_{R+M}$, with the factor $C\mathcal T_{R+M}^4$.

Combining \eqref{eq:inverse-radius}, \eqref{eq:inverse-derivative-envelope} and \eqref{eq:composition-polynomial-envelope}, take $a_*=4\beta_*+n+1=n+41$ and put
\[
 \mathcal W=C\mathfrak Z_*(1+\Lambda_*)^{4\beta_*}(1+\mathcal D^2)^{a_*}
\]
with a sufficiently large deterministic $C$. Since $1+\mathcal Q_{R+M}\le C(1+R)(1+\mathcal D^2)$, the bound for $\mathcal A_R$ in \eqref{eq:local-polynomial-bound} holds simultaneously for all $R\ge1$. For every finite $p\ge2$, H\"older's inequality gives
\begin{equation}\label{field-envelope-moments}
 \E\mathcal W^p
 \le C_p(\E\mathfrak Z_*^{3p})^{1/3}
       \big(\E(1+\Lambda_*)^{12\beta_*p}\big)^{1/3}
       \big(\E(1+\mathcal D^2)^{3a_*p}\big)^{1/3}<\infty.
\end{equation}
\end{proof}

\subsection{The It\^o--Wentzell formula for controlled jump diffusions}\label{subsec:local-evaluation}

\begin{lemma}\label{lem:local-evaluation}
Let Assumptions~\ref{ass:measurability}, \ref{ass:basic} and~\ref{ass:classical-jump} be satisfied. Let $(\Phi,\Psi,K)$ be as in Proposition~\ref{prop:local-moments}. For $u\in\mathcal U_{\mathrm{ad}}$, we have
\[
\begin{aligned}
 \mathrm d[\Phi_t(X_t^u)]
&=\big\{\costop{t}{X_{t-}^u}{u_t}-\costop{t}{X_{t-}^u}{\bu_t}-f(t,X_{t-}^u,u_t)\big\}\dt\\
 &\quad+\sum_j B_t^{u,j}\mathrm dW_t^j+\int_E J_t^u(e)\tn(\mathrm dt,\mathrm de),
\end{aligned}
\]
where $B^{u,j}$ and $J^u$ are given by \eqref{eq:eval-B}--\eqref{eq:eval-J}. Moreover,
\begin{align}
 &\Phi_\cdot(X_\cdot^u)\in\mathcal S^2,\label{eq:eval-sup}\\
 &B^{u,j}\in\mathcal H^2\quad(1\le j\le d),\qquad J^u\in\mathcal L^2_\nu,\label{eq:eval-mart}\\
&\E\int_0^T\left(|\costop{t}{X_{t-}^u}{u_t}|+|\costop{t}{X_{t-}^u}{\bu_t}|\right)\dt<\infty.\label{eq:eval-drift}
\end{align}
The same assertions hold for $X^{s,y;\bu}$ on $[s,T]$ with $u=\bu$ and deterministic $(s,y)$.
\end{lemma}
\begin{proof}
By Proposition~\ref{prop:classical-jump-construct}, $|\Phi_t(x)|\le (1+T)L_*$. For fixed $x$, almost surely $K_t(x,e)=\Delta\Phi_t(x)$ at every atom of $N$. By compensation, $|K_t(x,e)|\le2(1+T)L_*$ $m_J$-almost everywhere. Taking $x\in\mathbb Q^n$ and using continuity gives this bound simultaneously for all $x$. Hence $|J_t^u(e)|\le4(1+T)L_*$ even for unbounded jumps.

Put $\mathcal X^u=1+L_*+\sup_{t\le T}|X_t^u|$. The state estimate in Section~\ref{sec:model}, \eqref{eq:local-polynomial-bound} and H\"older's inequality give
\begin{equation}\label{eq:comparison-state-moments}
 \E(\mathcal X^u)^p+\E\mathcal A_{\mathcal X^u}^p<\infty
 \qquad(2\le p<\infty).
\end{equation}
For $x\in B_R$, $R\ge1$, and $v\in U$, put $\ell=1+|x|+|v|$. In $\jumpop{t}{x}{z}{e}$ only the linear term grows with $z$. By \eqref{eq:global-coeff-bound} and the Cauchy--Schwarz inequality,
\begin{equation}\label{field-generator-bound}
 |\costop{t}{x}{v}|\le C\left[(1+\|\Phi_{t-}\|_{C^2(B_R)})\ell^2
                  +\ell\sum_j\|\Psi_t^j\|_{C^1(B_R)}\right].
\end{equation}
Using \eqref{eq:eval-B} and Cauchy--Schwarz in time, we obtain
\begin{equation}\label{eq:trajectory-envelope}
\begin{aligned}
 &\int_0^T\left[\sum_j|B_t^{u,j}|^2+
|\costop{t}{X_{t-}^u}{u_t}|+|\costop{t}{X_{t-}^u}{\bu_t}|\right]\dt\\
 &\quad\le C(1+\mathcal A_{\mathcal X^u}^2)
 \left[(\mathcal X^u)^2+\int_0^T(|u_t|^2+|\bar u_t|^2)\dt\right].
\end{aligned}
\end{equation}
The right-hand side is integrable by \eqref{eq:admissible} and \eqref{eq:comparison-state-moments}. This proves \eqref{eq:eval-sup}--\eqref{eq:eval-drift}.

To meet the boundedness condition in Chen and Tang~\cite[(3.3)]{ChenTang2015}, we truncate only the jumps. In \eqref{eq:state} replace $z_t(e)=c(t,X_{t-}^u,u_t,e)$ by $z_t^m(e)=z_t(e)\one_{\{|z_t(e)|\le m\}}$, keeping the drift and diffusion evaluated along $X^u$. Write $X^m$ for the resulting semimartingale and put $\mu(\mathrm dt,\mathrm de)=N(\mathrm dt,\mathrm de)+\nu(\mathrm de)\dt$. Then
\[
 \sup_{t\le T}|X_t^m-X_t^u|
 \le\int_{(0,T]\times E}|z|\one_{\{|z|>m\}}\,\mathrm d\mu
 \longrightarrow0\quad\text{a.s.}
\]
Since $\nu(E)<\infty$, the total mass of $\mu$ has moments of all orders. By compensation and \eqref{eq:global-coeff-bound},
$\E\int|z|^p\,\mathrm d\mu=2\int|z|^p\,\mathrm dm_J<\infty$ for $p\ge2$. Thus $R=\mathcal X^u+\int|z|\,\mathrm d\mu$ and $\mathcal A_R$ have all finite moments by H\"older's inequality and \eqref{eq:local-polynomial-bound}.

By completeness, the common null event in Proposition~\ref{prop:local-moments} belongs to $\F_0$. Set $\Phi$ to zero there for all times and the integrands to zero on their predictable exceptional sets. Since $|c^0|\le L_*$, dominated convergence and \eqref{field-generator-bound} now give (A1)--(A2) of Chen and Tang~\cite{ChenTang2015}, so their Lemma~3.1 applies to $\Phi_t(X_t^m)$.

As $X^m$ stays in $B_R$, \eqref{eq:global-coeff-bound} and \eqref{field-generator-bound} bound the continuous drift terms in absolute value and the squared Brownian integrands by $C(1+\mathcal A_R^2)(R^2+|u_t|^2+|\bu_t|^2)+C\sum_j\|\Psi_t^j\|_{C^1(B_R)}^2$, integrable by \eqref{eq:admissible}, \eqref{eq:local-field-norm} and H\"older's inequality. The jump integrand is bounded by $4(1+T)L_*$ and $|\jumpop{t}{X^m_{t-}}{z_t^m(e)}{e}|\le6(1+T)L_*+\mathcal A_R|z_t(e)|$. By spatial continuity and dominated convergence, the drift converges in $L^1(m_0)$ and the stochastic integrands in $L^2(m_0)$ and $L^2(m_J)$, respectively. The isometries yield the formula, also on $[s,T]$.
\end{proof}

\subsection{Spatial derivatives of the solution of the BSIPDE}\label{subsec:field-differentiation}
To derive the adjoint equations, we need the semimartingale decompositions of $D\Phi_t(\bx_t)$ and $D^2\Phi_t(\bx_t)$.

\begin{lemma}\label{lem:field-differentiation}
Let Assumptions~\ref{ass:measurability}, \ref{ass:basic} and~\ref{ass:classical-jump} be satisfied and let $(\Phi,\Psi,K)$ be as in Proposition~\ref{prop:local-moments}. Fix a multi-index $\alpha$ with $|\alpha|\le2$.
\par\noindent\textup{(i)} For fixed $x\in\R^n$, differentiation of \eqref{eq:field} with respect to the state variable gives
\begin{equation}\label{eq:differentiated-field}
\left\{\begin{aligned}
 \mathrm d(D^\alpha\Phi_t)(x)&=-D_x^\alpha\big(\costop{t}{x}{\bu_t}\big)\dt
       +\sum_jD^\alpha\Psi_t^j(x)\mathrm dW_t^j
\\
 &\quad+\int_E D^\alpha K_t(x,e)\tn(\mathrm dt,\mathrm de),\\
 D^\alpha\Phi_T(x)&=D^\alpha g(x).
\end{aligned}\right.
\end{equation}
With probability one, the integral form of \eqref{eq:differentiated-field} holds simultaneously for all $(t,x)\in[0,T]\times\R^n$.
\par\noindent\textup{(ii)} For each $u\in\mathcal U_{\mathrm{ad}}$, the process $(D^\alpha\Phi_t(X_t^u))_{0\le t\le T}$ belongs to $\mathcal S^2$ and admits the semimartingale decomposition given by the It\^o--Wentzell formula. Its drift coefficient belongs to $L^1(m_0)$ and the integrands with respect to $W$ and $\tn$ belong to $\mathcal H^2$ and $\mathcal L^2_\nu$, respectively. For fixed $(s,y)\in[0,T]\times\R^n$, the same assertions hold on $[s,T]$ with $X^{s,y;\bu}$ in place of $X^u$.
\end{lemma}
\begin{proof}
\textup{(i)} \emph{Differentiation with respect to the state variable.}
Set $\Gamma_t=-\costop{t}{\cdot}{\bu_t}$ and $M=L_*$. Fix $R\ge1$. Since $|c^0|\le M$, the chain rule in the definition of $\mathcal G$ gives
\begin{equation}\label{eq:drift-local-C2}
 \begin{aligned}
 \|\Gamma_t\|_{C^2(B_R)}\le C\Big[1
   &+\|\Phi_{t-}\|_{C^4(B_{R+M})}
    +\sum_j\|\Psi_t^j\|_{C^3(B_{R+M})}\\
   &+\int_E\|K_t(\cdot,e)\|_{C^2(B_{R+M})}\nu(\mathrm de)\Big].
 \end{aligned}
\end{equation}
Differentiation under the integral follows from \eqref{eq:local-field-norm} on larger balls and $\nu(E)<\infty$. By Cauchy--Schwarz and Proposition~\ref{prop:local-moments}, $\E\int_0^T\|\Gamma_t\|_{C^2(B_R)}^2\dt<\infty$.

Let $h^\varepsilon=h*\zeta_\varepsilon$, where $\zeta_\varepsilon$ is a standard mollifier supported in $B_\varepsilon$, $0<\varepsilon<1$. For $x\in B_R$ and $(H,m)=(\Psi^j,m_0)$ or $(K,m_J)$,
\[
 \int_{\R^n}|D^\alpha\zeta_\varepsilon(x-y)|\,\|H(y)\|_{L^2(m)}\dd y
 \le\|D^\alpha\zeta_\varepsilon\|_{L^1}(\E\mathcal A_{R+1}^2)^{1/2}<\infty.
\]
Convolving \eqref{eq:field} with $D^\alpha\zeta_\varepsilon$ and applying the stochastic Fubini theorem, we obtain
\[
 \mathrm d(D^\alpha\Phi_t^\varepsilon)
 =D^\alpha\Gamma_t^\varepsilon\dt
 +\sum_jD^\alpha(\Psi_t^j)^\varepsilon\mathrm dW_t^j
 +\int_E D^\alpha K_t^\varepsilon(\cdot,e)\tn(\mathrm dt,\mathrm de).
\]
Write $\|h\|_R=\sup_{B_R}|h|$. By the mean value theorem, $\sup_{t\le T}\|D^\alpha(\Phi_t^\varepsilon-\Phi_t)\|_R\le C\varepsilon\mathcal A_{R+1}$. Using \eqref{eq:local-field-norm}--\eqref{eq:local-polynomial-bound} and \eqref{eq:drift-local-C2} on $B_{R+1}$, we obtain by dominated convergence
\begin{equation}\label{eq:local-derivative-mollification}
 \begin{aligned}
 &\E\sup_{t\le T}\|D^\alpha(\Phi_t^\varepsilon-\Phi_t)\|_R^2\\
 &\quad{}+\E\int_0^T\Big[\|D^\alpha(\Gamma_t^\varepsilon-\Gamma_t)\|_R^2
      +\sum_j\|D^\alpha((\Psi_t^j)^\varepsilon-\Psi_t^j)\|_R^2\\
 &\quad\phantom{{}+\E\textstyle\int_0^T\Big[}{}+\int_E\|D^\alpha(K_t^\varepsilon-K_t)(\cdot,e)\|_R^2
                         \nu(\mathrm de)\Big]\dt\longrightarrow0.
 \end{aligned}
\end{equation}
For fixed $x$, the stochastic integral isometries and Doob's inequality yield \eqref{eq:differentiated-field} for all $t$ a.s.

For $x,y\in B_R$ and $p>\max\{n,2\}$, the Burkholder--Davis--Gundy inequality gives
\[
 \E\sup_{t\le T}\left|\sum_j\int_0^t
 [D^\alpha\Psi_s^j(x)-D^\alpha\Psi_s^j(y)]\mathrm dW_s^j\right|^p
 \le C_p\E\mathcal A_R^p\,|x-y|^p.
\]
Kolmogorov's theorem gives a version of the Brownian integral continuous in $x$ with values in $C([0,T])$. By compensation, the finitely many atoms of $N$ avoid the exceptional set for $K$ a.s. Hence the Poisson sum is continuous in $x$. So are its compensator and the drift integral by \eqref{eq:local-field-norm} and \eqref{eq:drift-local-C2}. Extending from $\mathbb Q^n$ by continuity proves (i).

\textup{(ii)} \emph{Application of the It\^o--Wentzell formula.}
Recall $z,z^m,X^m,R$ from the proof of Lemma~\ref{lem:local-evaluation}. Then $X^m\to X^u$ uniformly a.s. and all trajectories lie in $B_R$. By \eqref{eq:local-polynomial-bound}, $\mathcal A_{R+M}$ has all finite moments, so $D^\alpha\Phi_\cdot(X_\cdot^u)\in\mathcal S^2$.

With the versions in Lemma~\ref{lem:local-evaluation}, Proposition~\ref{prop:local-moments} and \eqref{eq:drift-local-C2} give the spatial regularity $C^2,C^0,C^1,C^0$ of $D^\alpha\Phi_t,D^\alpha\Gamma_t,D^\alpha\Psi_t,D^\alpha K_t$, respectively, as required by (A1) of Chen and Tang~\cite{ChenTang2015}. The same estimates and Cauchy--Schwarz give (A2). Since $|z^m|\le m$, their Lemma~3.1 applies to $D^\alpha\Phi_t(X_t^m)$. For the continuous terms, the pointwise bound in the proof of Lemma~\ref{lem:local-evaluation} applies with $\|\Psi_t^j\|_{C^3(B_R)}$ in place of $\|\Psi_t^j\|_{C^1(B_R)}$ and the additional term $\|\Gamma_t\|_{C^2(B_R)}$, integrable by \eqref{eq:drift-local-C2} and \eqref{eq:local-field-norm}. By dominated convergence the drift terms converge in $L^1(m_0)$ and the Brownian integrands in $L^2(m_0)$.

Define the predictable integrand
\[
H_t^m(e)=D^\alpha\Phi_{t-}(X^m_{t-}+z_t^m(e))-D^\alpha\Phi_{t-}(X^m_{t-})
+D^\alpha K_t(X^m_{t-}+z_t^m(e),e).
\]
Define $H$ similarly for $X^u,z$. Since $X^m_{t-}+z_t^m(e)$ may lie outside $B_R$, we estimate $H^m$ at the atoms of $N$. At each such $(t,e)$, (i) and \eqref{eq:predictable-jump-identity} give $\Delta(D^\alpha\Phi_t)(x)=D^\alpha K_t(x,e)$ for all $x$. Hence $H_t^m(e)=D^\alpha\Phi_t(X_t^m)-D^\alpha\Phi_{t-}(X^m_{t-})\to H_t(e)$, with both increments bounded by $2\mathcal A_R$. By compensation and dominated convergence,
\[
 \int|H^m-H|^2\dd m_J
 =\E\sum_{\tau_k\le T}|H_{\tau_k}^m(e_k)-H_{\tau_k}(e_k)|^2\longrightarrow0.
\]
The sum is bounded by $16N((0,T]\times E)\mathcal A_R^2\in L^1$. Similarly, $H\in\mathcal L^2_\nu$. The jump contribution to the drift is
\[
\int_E\big[H_t^m(e)-D^\alpha K_t(X^m_{t-},e)-D(D^\alpha\Phi_{t-})(X^m_{t-})z_t^m(e)\big]\nu(\mathrm de).
\]
Since $m_J$ is finite, $H^m\to H$ in $L^1(m_J)$. The other terms converge there by dominated convergence, using \eqref{eq:local-field-norm} on $B_R$ and $\E[\mathcal A_R\int_0^T\int_E|z_t(e)|\nu(\mathrm de)\dt]<\infty$. The isometries now yield the formula. The same proof applies on $[s,T]$.
\end{proof}

\section{Variation of the cost functional}\label{sec:identity}
We first represent $J(u)-J(\bu)$ for two admissible controls. When $\bu$ is optimal, we apply this identity to spike variations of $\bu$ to derive an integral variational inequality.

\subsection{A representation of the difference \texorpdfstring{$J(u)-J(\bar u)$}{J(u) minus J(u-bar)}}
\begin{theorem}\label{thm:identity}
Let Assumptions~\ref{ass:measurability}, \ref{ass:basic} and~\ref{ass:classical-jump} be satisfied for $\bu$. Let $(\Phi,\Psi,K)$ be as in Proposition~\ref{prop:local-moments}. Then for every $u\in\mathcal U_{\mathrm{ad}}$,
\begin{equation}\label{eq:identity}
 J(u)-J(\bu)=\E\int_0^T
    \left\{\costop{t}{X_{t-}^u}{u_t}
                  -\costop{t}{X_{t-}^u}{\bu_t}\right\}\dt.
\end{equation}
\end{theorem}
\begin{proof}
Apply the It\^o--Wentzell formula to $\Phi_t(X_t^u)$ as in Lemma~\ref{lem:local-evaluation}. At each atom $(t,e)$ of $N$, \eqref{eq:predictable-jump-identity} and \eqref{eq:eval-J} give
\begin{equation}\label{eq:totaljump}
\begin{aligned}
 \Phi_t(X_t^u)-\Phi_{t-}(X_{t-}^u)
 &=\Phi_{t-}\big(X_{t-}^u+c(t,X_{t-}^u,u_t,e)\big)-\Phi_{t-}(X_{t-}^u)\\
 &\quad+K_t\big(X_{t-}^u+c(t,X_{t-}^u,u_t,e),e\big).
\end{aligned}
\end{equation}
Subtracting $D\Phi_{t-}(X_{t-}^u)c(t,X_{t-}^u,u_t,e)$ and $K_t(X_{t-}^u,e)$ accounts for the compensators in \eqref{eq:state} and \eqref{eq:field}, respectively. This gives $\jumpop{t}{X_{t-}^u}{c(t,X_{t-}^u,u_t,e)}{e}$. The continuous covariation contributes $\sum_j D\Psi_t^j(X_{t-}^u)\sigma^j(t,X_{t-}^u,u_t)$. Thus $\Phi_t(X_t^u)$ has drift coefficient
\begin{equation}\label{eq:composition-drift}
 \costop{t}{X_{t-}^u}{u_t}-\costop{t}{X_{t-}^u}{\bu_t}-f(t,X_{t-}^u,u_t).
\end{equation}
Adding $f(t,X_{t-}^u,u_t)$ to \eqref{eq:composition-drift} and integrating, we obtain
\begin{align*}
 \Phi_t(X_t^u)+\int_0^t f(s,X_{s-}^u,u_s)\,\mathrm ds
 ={}&\Phi_0(x_0)+\mathcal M_t^u\\
 &+\int_0^t\big\{\costop{s}{X_{s-}^u}{u_s}-\costop{s}{X_{s-}^u}{\bu_s}\big\}\,\mathrm ds.
\end{align*}
Here $\mathcal M^u$ is the sum of the stochastic integrals in Lemma~\ref{lem:local-evaluation}, a square-integrable martingale starting at zero by \eqref{eq:eval-mart}. By \eqref{eq:eval-drift} we may take expectations at $t=T$. Since $\Phi_T=g$ and $\E\Phi_0(x_0)=J(\bu)$ by \eqref{eq:continuation}, this proves \eqref{eq:identity}.
\end{proof}

\subsection{An estimate for the state process under a spike variation}
In \eqref{eq:identity} both terms are evaluated at $X^u_{t-}$. To pass to $\bx_{t-}$, we estimate the state increment under a spike variation.

\begin{lemma}\label{lem:spike-estimate}
Let Assumptions~\ref{ass:measurability} and~\ref{ass:basic} be satisfied. Let $\bu,\widehat u\in\mathcal U_{\mathrm{ad}}$, let $I\subset[0,T]$ be a deterministic interval of length $\varepsilon$ and let $\rho\le T$ be a stopping time. Set $u^I=\widehat u$ on $I\cap[0,\rho]$ and $u^I=\bu$ elsewhere. Fix $p\ge2$. If $p>2$, assume in addition that $\|c(t,x,v,\cdot)-c(t,y,v,\cdot)\|_{p,\nu}\le L_p|x-y|$ uniformly in $(t,\omega,v)$. Then
\begin{equation}\label{eq:correct-spike-estimate}
 \E\sup_{t\leq T}|X_t^{u^I}-\bx_t|^p
             \leq C_p(\varepsilon^{p/2}+\varepsilon).
\end{equation}
Here $C_p$ may depend on $\|\bar u\|_p$ and $\|\widehat u\|_p$, but is independent of $I$ and $\rho$.
\end{lemma}
\begin{proof}
The left-continuous adapted process $\one_{[0,\rho]}$ is predictable, so $u^I$ is admissible. Put $\Delta X=X^{u^I}-\bx$ and $F_p(t)=\E\sup_{s\le t}|\Delta X_s|^p$. For $h=b,\sigma,c$, suppressing the mark, write $\Delta h=\Delta_xh+\Delta_uh$, where
\begin{align*}
 \Delta_xh_t&=h(t,X^{u^I}_{t-},u_t^I)-h(t,\bx_{t-},u_t^I),\\
 \Delta_uh_t&=h(t,\bx_{t-},u_t^I)-h(t,\bx_{t-},\bar u_t).
\end{align*}
By \eqref{eq:global-coeff-bound}, $|\Delta_x b_t|+|\Delta_x\sigma_t|+\|\Delta_x c_t\|_{2,\nu}\le L|\Delta X_{t-}|$. For predictable $H$ we use the maximal inequality of Marinelli and R\"ockner~\cite[preprint, p.~4, Theorem~3.2, $\alpha=2$]{MarinelliRockner2014},
\begin{align}\label{eq:poisson-bdg}
 &\E\sup_{t\leq T}\left|\int_0^t\int_E H_s(e)\tn(\mathrm ds,\mathrm de)\right|^p\notag\\
 &\quad\leq C_p\E\left(\int_0^T\int_E|H_s(e)|^2\nu(\mathrm de)\mathrm ds\right)^{p/2}
       +C_p\E\int_0^T\int_E|H_s(e)|^p\nu(\mathrm de)\mathrm ds.
\end{align}
Put $L_2=L$. For $H=\Delta_x c$, H\"older's inequality in time gives
\[
 \E\left(\int_0^t\|\Delta_xc_s\|_{2,\nu}^2\,\mathrm ds\right)^{p/2}
 +\E\int_0^t\|\Delta_xc_s\|_{p,\nu}^p\,\mathrm ds
 \le (L^pt^{p/2-1}+L_p^p)\int_0^tF_p(s)\,\mathrm ds.
\]
By \eqref{eq:global-coeff-bound} and the state estimate in Section~\ref{sec:model}, for a.e. $t$,
\[
 \E\big[|\Delta_ub_t|^p+|\Delta_u\sigma_t|^p+
          \|\Delta_uc_t\|_{2,\nu}^p+\|\Delta_uc_t\|_{p,\nu}^p\big]
 \le C_p\one_I(t).
\]
For $H=\Delta_u c$, the second term on the right of \eqref{eq:poisson-bdg} is bounded by $C_p\varepsilon$, and H\"older's inequality on $I$ bounds the first by $C_p\varepsilon^{p/2}$. Applying H\"older's inequality to the drift and the Burkholder--Davis--Gundy inequality to the Brownian integral gives
\[
 F_p(t)\le C_p\left(\varepsilon^p+\varepsilon^{p/2}+\varepsilon+
                     \int_0^t F_p(s)\dd s\right).
\]
Gronwall's inequality and $\varepsilon\le T$ give \eqref{eq:correct-spike-estimate}.
\end{proof}

\subsection{An integral variational inequality}
Under Assumptions~\ref{ass:measurability}, \ref{ass:basic} and~\ref{ass:classical-jump} for $\bu$, write the increment in the control variable as
\begin{equation}
 \label{eq:diffop}\diffG{t}{x}{v}=\costop{t}{x}{v}-\costop{t}{x}{\bu_t},\qquad v\in U.
\end{equation}
To control the growth of $\costop{t}{x}{v}$, put $a=a_*+1$ and
\[
 Z_t^*=\sum_{\ell=0}^\infty 2^{-\ell a}
 \left(\|\Phi_{t-}\|_{C^2(B_{2^\ell})}
       +\sum_j\|\Psi_t^j\|_{C^1(B_{2^\ell})}\right).
\]
Proposition~\ref{prop:local-moments} and Minkowski's inequality give
$\|Z^*\|_{L^2(m_0)}\le C\sum_{\ell\ge0}2^{-\ell(a-a_*)}<\infty$.
Choosing the least $\ell\ge0$ for which $|x|\le2^\ell$ in \eqref{field-generator-bound} yields
\begin{equation}\label{eq:envelope}
 |\costop{t}{x}{v}|\le C(1+Z_t^*)(1+|x|+|v|)^{a+2}.
\end{equation}
For $m_0$-a.e. $(t,\omega)$, $(x,v)\mapsto\costop{t}{x}{v}$ is continuous. It suffices to consider the jump integral. If $(x_i,v_i)\to(x,v)$, then $c_i=c(t,x_i,v_i,\cdot)\to c(t,x,v,\cdot)$ in $L^2(E,\nu)$. This gives convergence of the linear term by Cauchy--Schwarz. Every subsequence has a further subsequence along which $c_i$ converges $\nu$-a.e. Spatial continuity and the uniform bounds on $\Phi_{t-}$ and $K_t$ in Lemma~\ref{lem:local-evaluation} give convergence of the remaining integrals by dominated convergence, with the same limit for every such subsequence.

\begin{lemma}\label{lem:localize}
Let $\bu$ be optimal and let Assumptions~\ref{ass:measurability}, \ref{ass:basic} and~\ref{ass:classical-jump} be satisfied for $\bu$. Then for every $\widehat u\in\mathcal U_{\mathrm{ad}}$,
\begin{equation}\label{eq:integrated-inequality}
 \E\int_0^T \diffG{t}{\bx_{t-}}{\widehat u_t}\dt\geq0.
\end{equation}
\end{lemma}
\begin{proof}
Let $\pi=\{0=t_0<\cdots<t_k=T\}$, $I_i=(t_i,t_{i+1}]$, $\delta_i=t_{i+1}-t_i$ and $|\pi|=\max_i\delta_i$. For each $i$ set $u^i=\widehat u$ on $I_i$ and $u^i=\bu$ elsewhere. Put $X^i=X^{u^i}$ and $Y^\pi_t=X^i_{t-}$ on $I_i$. Since $\diffG{t}{x}{u_t^i}=0$ off $I_i$, optimality and \eqref{eq:identity} give
\begin{equation}\label{eq:sum-variations}
 0\le\sum_i[J(u^i)-J(\bar u)]
   =\E\int_0^T\diffG{t}{Y^\pi_t}{\widehat u_t}\dt.
\end{equation}
Lemma~\ref{lem:spike-estimate} with $p=2$ and $\rho=T$ yields
\[
 \E\int_0^T |Y^\pi_t-\bx_{t-}|^2\dt
 \le\sum_i\delta_i\,\E\sup_{t\le T}|X^i_t-\bx_t|^2
 \le C\sum_i\delta_i^2\le CT|\pi|.
\]
By continuity in $x$, $\diffG{t}{Y^\pi_t}{\widehat u_t}\to\diffG{t}{\bx_{t-}}{\widehat u_t}$ in $m_0$-measure as $|\pi|\to0$. Since $\|u^i\|_p^p\le\|\bu\|_p^p+\|\widehat u\|_p^p$, the state estimate in Section~\ref{sec:model} gives $\sup_\pi\E\int_0^T|Y^\pi_t|^p\dt<\infty$ for every $p\ge2$. Taking $p=4(a+2)$, we obtain from \eqref{eq:envelope} and H\"older's inequality
\[
 \sup_\pi\|\diffG{\cdot}{Y^\pi}{\widehat u}\|_{L^{4/3}(m_0)}
 \le C\|1+Z^*\|_{L^2(m_0)}
       \sup_\pi\|(1+|Y^\pi|+|\widehat u|+|\bu|)^{a+2}\|_{L^4(m_0)}
 <\infty .
\]
By uniform integrability, \eqref{eq:sum-variations} yields \eqref{eq:integrated-inequality} as $|\pi|\to0$.
\end{proof}

\section{A general stochastic maximum principle}\label{sec:nonconvex}

Throughout this section, let Assumptions~\ref{ass:measurability}, \ref{ass:basic} and~\ref{ass:classical-jump} be satisfied for $\bu$. We rewrite \eqref{eq:integrated-inequality} in terms of the Hamiltonian and the random field immediately after a jump. The adjoint equations are derived in Section~\ref{sec:adjoint}.

\subsection{A representation of the integrand in the variational inequality}\label{sec:terms}
Recall that $\VV_t^e=\Phi_{t-}+K_t(\cdot,e)$ by \eqref{eq:postjump-field}. Define
\begin{align}
 p_t&=D\Phi_t(\bx_t),\qquad P_t=D^2\Phi_t(\bx_t),\label{eq:pP}\\
 q_t^j&=D\Psi_t^j(\bx_{t-})+P_{t-}\sigma^j(t,\bx_{t-},\bu_t),\label{eq:qpost}\\
 r_t(e)&=D\VV_t^e\big(\bx_{t-}+c(t,\bx_{t-},\bu_t,e)\big)-p_{t-}.\label{eq:r}
\end{align}
By Proposition~\ref{prop:local-moments},
\begin{equation}\label{eq:Pprocess}
 p_{t-}=D\Phi_{t-}(\bx_{t-}),\qquad P_{t-}=D^2\Phi_{t-}(\bx_{t-}).
\end{equation}
Both $\bx_{t-}$ and $\bx_{t-}+c(t,\bx_{t-},\bu_t,e)$ lie in the ball $B_{\mathcal X^{\bu}}$ of Lemma~\ref{lem:local-evaluation}. Since $\sigma(t,\bx_{t-},\bu_t)$ is bounded, \eqref{eq:local-field-norm} and \eqref{eq:comparison-state-moments} give
\[
 \begin{aligned}
 &\E\sup_{t\le T}(|p_t|^2+|P_t|^2)
  +\E\int_0^T\left(\sum_j|q_t^j|^2
                  +\int_E|r_t(e)|^2\nu(\mathrm de)\right)\dt\\
 &\qquad\le C\E\big(1+\mathcal A_{\mathcal X^{\bu}}^2\big)<\infty.
 \end{aligned}
\]
By Proposition~\ref{prop:local-moments}, $q$ and $r$ are predictable. Thus $p,P\in\mathcal S^2$, $q\in\mathcal H^2$ and $r\in\mathcal L^2_\nu$.

For $v\in U$, write
\begin{equation}
\begin{aligned}
 \delta b_t(v)&=b(t,\bx_{t-},v)-b(t,\bx_{t-},\bu_t),\\
 \delta\sigma_t^j(v)&=\sigma^j(t,\bx_{t-},v)-\sigma^j(t,\bx_{t-},\bu_t),\\
 \delta f_t(v)&=f(t,\bx_{t-},v)-f(t,\bx_{t-},\bu_t),
\end{aligned}
\end{equation}
and, for $e\in E$,
\begin{equation}
 \delta c_t(e,v)=c(t,\bx_{t-},v,e)-c(t,\bx_{t-},\bu_t,e).
\end{equation}
We use the sign convention of Mou and Yong~\cite[p.~545, (3.1)]{MouYong2007}. With cost multiplier one, the Hamiltonian of Tang and Li~\cite[p.~1457]{TangLi1994} reads
\begin{equation}\label{eq:H}
 \medmuskip=1.8mu \thickmuskip=3mu \thinmuskip=1.25mu
 \HH(t,x,u,p,q,r)=f(t,x,u)+\ip p{b(t,x,u)}
       +\sum_j\ip{q^j}{\sigma^j(t,x,u)}
       +\int_E\ip{r(e)}{c(t,x,u,e)}\nu(\mathrm de).
\end{equation}
Its increment at the reference state is
\begin{equation}\label{eq:Hinc}
 \Delta\HH_t(v)=\HH(t,\bx_{t-},v,p_{t-},q_t,r_t)
              -\HH(t,\bx_{t-},\bu_t,p_{t-},q_t,r_t).
\end{equation}
For the jump term, subtract the linear part of the change in the conditional expected cost at the state immediately after the jump under $\bu$. This gives
\begin{equation}\label{eq:remainder}
\begin{aligned}
 \mathcal R_t(e,v)
 &=\VV_t^e\big(\bx_{t-}+c(t,\bx_{t-},v,e)\big)-\VV_t^e\big(\bx_{t-}+c(t,\bx_{t-},\bu_t,e)\big)\\
 &\quad-\Big\langle D\VV_t^e\big(\bx_{t-}+c(t,\bx_{t-},\bu_t,e)\big),\,c(t,\bx_{t-},v,e)-c(t,\bx_{t-},\bu_t,e)\Big\rangle.
\end{aligned}
\end{equation}
It follows from \eqref{eq:r} that
\begin{equation}\label{eq:Jdirect}
\begin{aligned}
 &\VV_t^e\big(\bx_{t-}+c(t,\bx_{t-},v,e)\big)-\VV_t^e\big(\bx_{t-}+c(t,\bx_{t-},\bu_t,e)\big)
       -\ip{p_{t-}}{\delta c_t(e,v)}\\
 &\qquad=\ip{r_t(e)}{\delta c_t(e,v)}+\mathcal R_t(e,v).
\end{aligned}
\end{equation}
Taylor's formula with integral remainder yields
\begin{equation}\label{eq:integralremainder}
\medmuskip=2.5mu \thickmuskip=3.5mu \thinmuskip=1.8mu
 \mathcal R_t(e,v)=\int_0^1(1-\theta)\,D^2\VV_t^e\big(\bx_{t-}+c(t,\bx_{t-},\bu_t,e)+\theta\,\delta c_t(e,v)\big)[\delta c_t(e,v),\delta c_t(e,v)]\,\mathrm d\theta.
\end{equation}

\begin{lemma}\label{lem:algebra}
For $m_0$-almost every $(t,\omega)$ and all $v\in U$,
\begin{equation}\label{eq:algebra}
 \diffG{t}{\bx_{t-}}{v}
 =\Delta\HH_t(v)+\frac12\sum_j\ip{P_{t-}\delta\sigma_t^j(v)}{\delta\sigma_t^j(v)}
 +\int_E\mathcal R_t(e,v)\nu(\mathrm de).
\end{equation}
\end{lemma}
\begin{proof}
By \eqref{eq:qpost} and the symmetry of $P_{t-}$,
\begin{equation}
\begin{aligned}
 &\tfrac12 P_{t-}[\sigma^j(t,\bx_{t-},v),\sigma^j(t,\bx_{t-},v)]
 -\tfrac12 P_{t-}[\sigma^j(t,\bx_{t-},\bu_t),\sigma^j(t,\bx_{t-},\bu_t)]\\
 &\quad+D\Psi_t^j(\bx_{t-})\delta\sigma_t^j(v)
 =\ip{q_t^j}{\delta\sigma_t^j(v)}
     +\tfrac12\ip{P_{t-}\delta\sigma_t^j(v)}{\delta\sigma_t^j(v)}.
\end{aligned}
\end{equation}
Expanding $\mathcal I$ and using \eqref{eq:Jdirect} gives
\begin{equation}\label{eq:jumpdifference}
\begin{aligned}
 &\jumpop{t}{\bx_{t-}}{c(t,\bx_{t-},v,e)}{e}
  -\jumpop{t}{\bx_{t-}}{c(t,\bx_{t-},\bu_t,e)}{e}\\
 &\qquad=\ip{r_t(e)}{\delta c_t(e,v)}+\mathcal R_t(e,v).
\end{aligned}
\end{equation}
By Lemma~\ref{lem:local-evaluation} and its proof, $\VV_t^e$ is uniformly bounded for $\nu$-a.e. $e$. Since $\nu(E)<\infty$ and $r_t,\delta c_t(\cdot,v)\in L^2(E,\nu;\R^n)$, \eqref{eq:Jdirect} gives $\mathcal R_t(\cdot,v)\in L^1(E,\nu)$ by Cauchy--Schwarz. Integrating \eqref{eq:jumpdifference} in $e$ and adding the running cost, drift and diffusion increments gives \eqref{eq:algebra} by \eqref{eq:Hinc}.
\end{proof}

\begin{lemma}\label{lem:common-control-continuity}
There is a predictable set $D_0$ of full $m_0$-measure on which $v\mapsto\diffG{t}{\bx_{t-}}{v}$ is finite and continuous on $U$. Setting it equal to zero off $D_0$ gives a predictable process for each $v\in U$.
\end{lemma}
\begin{proof}
The exceptional sets in Assumption~\ref{ass:basic} and Proposition~\ref{prop:local-moments} are independent of $x,v$. By spatial continuity the bound on $K$ in Lemma~\ref{lem:local-evaluation} extends from $\mathbb Q^n$ to $\R^n$. Fubini's theorem gives a common predictable set $D_0$ on which this bound holds for $\nu$-a.e. $e$ and all $x$. The argument following \eqref{eq:envelope} gives continuity in $v$. Predictability follows from \eqref{eq:diffop} and that of $\bx_-$.
\end{proof}

\subsection{Statement and proof of the maximum principle}
\begin{theorem}\label{thm:maximum}
Let $(\bx,\bu)$ be an optimal pair and let Assumptions~\ref{ass:measurability}, \ref{ass:basic} and~\ref{ass:classical-jump} be satisfied for $\bu$. Let $(\Phi,\Psi,K)$ be as in Proposition~\ref{prop:local-moments} and $p,P,q,r$ as in \eqref{eq:pP}--\eqref{eq:r}. Then, outside a single predictable $m_0$-null set,
\begingroup
\small
\medmuskip=2mu \thickmuskip=3mu \thinmuskip=1.5mu
\begin{align}
 &\HH(\xi,v,p_{t-},q_t,r_t)-\HH(\xi,\bu_t,p_{t-},q_t,r_t)\notag\\*
 &\quad+\int_E\big\{\VV_t^e(\bx_{t-}+c(\xi,v,e))-\VV_t^e(\bx_{t-}+c(\xi,\bu_t,e))
 -\langle D\VV_t^e(\bx_{t-}+c(\xi,\bu_t,e)),c(\xi,v,e)-c(\xi,\bu_t,e)\rangle\big\}\nu(\mathrm de)\notag\\*
 &\quad+\frac12\sum_{j=1}^d\Big\langle P_{t-}\big[\sigma^j(\xi,v)-\sigma^j(\xi,\bu_t)\big],
               \sigma^j(\xi,v)-\sigma^j(\xi,\bu_t)\Big\rangle
 \,\Big|_{\xi=(t,\bx_{t-})}\ge 0,\quad \forall v\in U,\label{eq:maximum}
\end{align}
\endgroup
or, equivalently,
\[
 \costop{t}{\bx_{t-}}{\bu_t}=\min_{v\in U}\costop{t}{\bx_{t-}}{v}.
\]
Here $\VV_t^e=\Phi_{t-}+K_t(\cdot,e)$ as in \eqref{eq:postjump-field}.
\end{theorem}

\pagebreak
\begin{proof}
Take $D_0$ in Lemma~\ref{lem:common-control-continuity} so that \eqref{eq:algebra} holds there for every $v\in U$. By \eqref{eq:remainder}, the left-hand side of \eqref{eq:maximum} equals $\diffG{t}{\bx_{t-}}{v}$. For fixed $v\in U$ this increment is predictable by Lemma~\ref{lem:common-control-continuity} and integrable by \eqref{eq:envelope}. On the predictable set $B_v=\{\diffG{t}{\bx_{t-}}{v}<0\}$ take $\widehat u_t=v$, and take $\widehat u_t=\bu_t$ elsewhere. Then $\widehat u$ is admissible by \eqref{eq:admissible}. Since $\diffG{t}{\bx_{t-}}{\bu_t}=0$, \eqref{eq:integrated-inequality} gives
\begin{equation}\label{eq:negative-set}
 0\le\E\int_0^T\diffG{t}{\bx_{t-}}{\widehat u_t}\dt
   =\E\int_0^T\one_{B_v}\diffG{t}{\bx_{t-}}{v}\dt\le0.
\end{equation}
Hence $m_0(B_v)=0$. Let $U_0$ be a countable dense subset of $U$. On $D_0\setminus\bigcup_{w\in U_0} B_w$, the increment is nonnegative for every $v\in U_0$ and hence, by continuity, for every $v\in U$. This proves \eqref{eq:maximum}. By \eqref{eq:diffop}, the minimum is attained at $v=\bu_t$ without any compactness assumption on $U$.
\end{proof}

Following Yong and Zhou~\cite[Chapter~3, pp.~118--119]{YongZhou1999}, we call \eqref{eq:maximum} the variational inequality and its equivalent minimum form the maximum condition. Under the condition of Corollary~\ref{cor:quadratic}, the integral of $\mathcal R_t(e,v)$ reduces to the quadratic term in Tang and Li~\cite[(2.37)]{TangLi1994}.
\begin{remark}\label{rem:square-integrability}
In Theorem~\ref{thm:maximum}, it may be possible to relax the moment condition \eqref{eq:admissible} on admissible controls to square integrability by adapting the method of Tang and Wang~\cite{TangWang2026} for diffusion processes.
\end{remark}
\begin{corollary}\label{cor:Brownian}
Under the hypotheses of Theorem~\ref{thm:maximum}, assume that $c$ is independent of $u$. Then $\mathcal R_t(e,v)=0$, and
\[
\min_{v\in U}\left\{ \delta f_t(v)+\ip{p_{t-}}{\delta b_t(v)}
 +\sum_j\ip{q_t^j}{\delta\sigma_t^j(v)}
 +\frac12\sum_j\ip{P_{t-}\delta\sigma_t^j(v)}{\delta\sigma_t^j(v)}\right\}=0
\]
for $m_0$-almost every $(t,\omega)$.
\end{corollary}
\begin{proof}
Since $\delta c_t(e,v)=0$, the result follows from \eqref{eq:H}, \eqref{eq:remainder} and \eqref{eq:maximum}.
\end{proof}

The state and adjoint processes may still jump. If $c=0$ and all data and controls are adapted to the Brownian filtration, the condition reduces to that of Peng~\cite{Peng1990} for diffusions.

\begin{remark}\label{rem:pure-jump}
If $b=\sigma=0$, the maximum condition becomes, $m_0$-almost everywhere,
\begin{equation}\label{eq:pure-jump-MP}
\begin{aligned}
 \min_{v\in U}\Big\{& f(t,\bx_{t-},v)-f(t,\bx_{t-},\bu_t)\\
 &+\int_E\Big[\VV_t^e\big(\bx_{t-}+c(t,\bx_{t-},v,e)\big)-\VV_t^e\big(\bx_{t-}+c(t,\bx_{t-},\bu_t,e)\big)\\
 &\phantom{{}+\textstyle\int_E\Big[}{}-D\Phi_{t-}(\bx_{t-})\big(c(t,\bx_{t-},v,e)-c(t,\bx_{t-},\bu_t,e)\big)\Big]\nu(\mathrm de)\Big\}=0.
\end{aligned}
\end{equation}
The term involving $D\Phi_{t-}(\bx_{t-})$ comes from the compensator in the state equation. If $K=0$, then $\VV_t^e=\Phi_{t-}$.
\end{remark}

\section{The adjoint equations}\label{sec:adjoint}

We derive the adjoint equations by applying Lemma~\ref{lem:field-differentiation} to $D\Phi$ and $D^2\Phi$ along $\bx$. For diffusions, Zhou~\cite[(3.12)]{Zhou1991Unified} bounds the increment of the value function by that of the conditional expected cost under a fixed optimal control. His example in \cite[Section~7]{Zhou1991Unified} shows that the Hessian of a smooth value function need not coincide with the second-order adjoint process. For the relation between adjoint processes and the value function, see also Zhou~\cite[Theorem~3.1]{Zhou1990SDE}, Yong and Zhou~\cite[Chapter~5, Theorem~4.1]{YongZhou1999} and, for recursive control with random coefficients, Dong, Meng and Zhang~\cite{DongMengZhang2024}.

\subsection{The first-order adjoint equation}
In this section we differentiate with respect to $x$ before setting $x=\bx_{t-}$. Put
\begin{equation}
A_t=b_x(t,\bx_{t-},\bu_t),\qquad C_t^j=\sigma_x^j(t,\bx_{t-},\bu_t),\qquad
 D_t(e)=c_x(t,\bx_{t-},\bu_t,e).
\end{equation}
We differentiate $\HH$ in $x$ with $(u,p,q,r)$ fixed. The superscript $0$ denotes evaluation at $(t,\bx_{t-},\bu_t,p_{t-},q_t,r_t)$. Thus
\begin{equation}\label{eq:Hx}
 \HH_x^0=A_t^{\top}p_{t-}+\sum_j(C_t^j)^{\top}q_t^j+f_x^0
                 +\int_E D_t(e)^{\top}r_t(e)\nu(\mathrm de).
\end{equation}

\begin{proposition}\label{prop:first}
Let Assumptions~\ref{ass:measurability}, \ref{ass:basic} and~\ref{ass:classical-jump} be satisfied. The triple $(p,q,r)$ defined by \eqref{eq:pP}--\eqref{eq:r} is the unique square-integrable solution of the first-order adjoint equation
\begin{equation}\label{eq:first-adjoint}
\left\{\begin{aligned}
 \mathrm dp_t&=-\HH_x^0\dt+\sum_jq_t^j\mathrm dW_t^j
          +\int_Er_t(e)\tn(\mathrm dt,\mathrm de),\\
 p_T&=g_x(\bx_T).
\end{aligned}\right.
\end{equation}
\end{proposition}
\begin{proof}
By Lemma~\ref{lem:field-differentiation}, the It\^o--Wentzell formula applies to $D\Phi_t(\bx_t)$. We obtain $q_t^j$ and $r_t(e)$ in \eqref{eq:qpost}--\eqref{eq:r} as the integrands with respect to $W^j$ and $\tn$, respectively.

For the jump terms, apply the chain rule to $\mathcal I$ and then set $x=\bx_{t-}$. By \eqref{eq:r} and \eqref{eq:Pprocess},
\begin{equation}\label{eq:jump-gradient}
\begin{aligned}
 D_x\big(\jumpop{t}{x}{c(t,x,\bu_t,e)}{e}\big)\big|_{x=\bx_{t-}}
 &=D\VV_t^e\big(\bx_{t-}+c(t,\bx_{t-},\bu_t,e)\big)-D\VV_t^e(\bx_{t-})\\
 &\quad-P_{t-}c(t,\bx_{t-},\bu_t,e)+D_t(e)^\top r_t(e).
\end{aligned}
\end{equation}
The first three terms on the right also occur in the compensator in the It\^o--Wentzell formula. Subtracting \eqref{eq:jump-gradient} leaves $-D_t(e)^\top r_t(e)$ under the $\nu$-integral.
For $\xi\in\R^n$, the terms involving $b^0$ give
\[
-D_x\big[D\Phi_{t-}(x)b^0(t,x)\big][\xi]
 +D^2\Phi_{t-}(x)[b^0(t,x),\xi]
 =-D\Phi_{t-}(x)[A_t\xi]
 =-\langle A_t^{\top}p_{t-},\xi\rangle,
\]
and the running cost contributes $-D_xf^0[\xi]$. For each $j$, differentiating the diffusion terms and adding the quadratic variation and covariation terms gives, at $x=\bx_{t-}$,
\begin{align*}
 &-D_x\left(\tfrac12D^2\Phi_{t-}[\sigma^{0,j},\sigma^{0,j}]+D\Psi_t^j\,\sigma^{0,j}\right)[\xi]\\
 &\quad+\tfrac12D^3\Phi_{t-}[\sigma^{0,j},\sigma^{0,j},\xi]+D^2\Psi_t^j[\sigma^{0,j},\xi]\\
 &\qquad=-D^2\Phi_{t-}[\sigma^{0,j},C_t^j\xi]-D\Psi_t^j[C_t^j\xi]
       =-\langle (C_t^j)^{\top}q_t^j,\xi\rangle
\end{align*}
by \eqref{eq:qpost}.
Summing over $j$ and using $\Phi_T=g$ gives \eqref{eq:first-adjoint}. By Assumption~\ref{ass:classical-jump} and $\nu(E)<\infty$, the generator is Lipschitz in $(p,q,r)$ and bounded at the origin. Uniqueness follows from Tang and Li~\cite[Lemma~2.4]{TangLi1994}.
\end{proof}

\subsection{The second-order adjoint equation}
Define
\begin{align}
 Q_t^j&=D^2\Psi_t^j(\bx_{t-})+D^3\Phi_{t-}(\bx_{t-})[\sigma^j(t,\bx_{t-},\bu_t),\cdot,\cdot],\label{eq:Q}\\
 R_t(e)&=D^2\VV_t^e\big(\bx_{t-}+c(t,\bx_{t-},\bu_t,e)\big)-P_{t-}.\label{eq:Rprocess}
\end{align}
The dots in \eqref{eq:Q} denote the two arguments $\xi,\zeta\in\R^n$ of the bilinear form. The matrices $P,Q^j,R(e)$ are symmetric. By Lemma~\ref{lem:field-differentiation}, $P\in\mathcal S^2$, $Q\in\mathcal H^2$ and $R\in\mathcal L^2_\nu$. Differentiating \eqref{eq:H} twice in $x$ gives
\begin{equation}\label{eq:Hxx}
 \HH_{xx}^0=f_{xx}^0+p_{t-}\cdot b_{xx}^0
          +\sum_jq_t^j\cdot\sigma_{xx}^{0,j}
          +\int_Er_t(e)\cdot c_{xx}^0(e)\nu(\mathrm de),
\end{equation}
where, for instance, $(r\cdot c_{xx}^0)[\xi,\zeta]=\ip r{c_{xx}^0[\xi,\zeta]}$.

\begin{proposition}\label{prop:second}
Let Assumptions~\ref{ass:measurability}, \ref{ass:basic} and~\ref{ass:classical-jump} be satisfied. The triple $(P,Q,R)$ defined by \eqref{eq:pP}, \eqref{eq:Q} and \eqref{eq:Rprocess} is the unique square-integrable solution of the second-order adjoint equation
\begin{equation}\label{eq:second-adjoint}
\left\{\begin{aligned}
 \mathrm dP_t&=-\Big\{A_t^{\top}P_{t-}+P_{t-}A_t+\HH_{xx}^0\\
 &\qquad{}+\sum_j\big[(C_t^j)^{\top}P_{t-}C_t^j+(C_t^j)^{\top}Q_t^j+Q_t^jC_t^j\big]\\
 &\qquad{}+\int_E\big[D_t(e)^{\top}(P_{t-}+R_t(e))D_t(e)
                 +D_t(e)^{\top}R_t(e)+R_t(e)D_t(e)\big]\nu(\mathrm de)\Big\}\dt\\
 &\quad+\sum_jQ_t^j\mathrm dW_t^j+\int_ER_t(e)\tn(\mathrm dt,\mathrm de),\\
 P_T&=g_{xx}(\bx_T).
\end{aligned}\right.
\end{equation}
\end{proposition}
\begin{proof}
By Lemma~\ref{lem:field-differentiation}, the It\^o--Wentzell formula for $D^2\Phi_t(\bx_t)$ gives \eqref{eq:Q} and \eqref{eq:Rprocess} as the stochastic integrands. To compute the drift, fix $\xi,\zeta\in\R^n$. We evaluate the derivatives at $x=\bx_{t-}$. For the drift $b^0$,
\begin{align*}
 D^2(D\Phi_{t-}\,b^0)[\xi,\zeta]
 &=D^3\Phi_{t-}[b^0,\xi,\zeta]+P_{t-}[\xi,A_t\zeta]+P_{t-}[\zeta,A_t\xi]\\
 &\quad+p_{t-}\cdot b_{xx}^0[\xi,\zeta].
\end{align*}
The first term cancels with the drift term due to $b^0$ in the It\^o--Wentzell formula. Together with the running cost, this leaves $-A_t^\top P_{t-}-P_{t-}A_t-p_{t-}\cdot b_{xx}^0-f_{xx}^0$.

For each $j$, the product rule gives
\begin{align*}
 &D^2\left(\tfrac12D^2\Phi_{t-}[\sigma^{0,j},\sigma^{0,j}]\right)[\xi,\zeta]\\
 &\quad=\tfrac12D^4\Phi_{t-}[\sigma^{0,j},\sigma^{0,j},\xi,\zeta]
     +D^3\Phi_{t-}[\sigma^{0,j},\xi,C_t^j\zeta]+D^3\Phi_{t-}[\sigma^{0,j},\zeta,C_t^j\xi]\\
 &\qquad+P_{t-}[C_t^j\xi,C_t^j\zeta]+P_{t-}[\sigma^{0,j},D^2\sigma^{0,j}[\xi,\zeta]],\\
 &D^2(D\Psi_t^j\,\sigma^{0,j})[\xi,\zeta]\\
 &\quad=D^3\Psi_t^j[\sigma^{0,j},\xi,\zeta]+D^2\Psi_t^j[\xi,C_t^j\zeta]
     +D^2\Psi_t^j[\zeta,C_t^j\xi]+D\Psi_t^j[D^2\sigma^{0,j}[\xi,\zeta]].
\end{align*}
The quadratic variation and covariation terms cancel the terms involving $D^4\Phi_{t-}$ and $D^3\Psi_t^j$, respectively. By \eqref{eq:qpost} and \eqref{eq:Q}, the remaining contribution to the drift is
\[
 -P_{t-}[C_t^j\xi,C_t^j\zeta]-Q_t^j[\xi,C_t^j\zeta]-Q_t^j[\zeta,C_t^j\xi]
             -\langle q_t^j,D^2\sigma^{0,j}[\xi,\zeta]\rangle.
\]
The first three terms give $-((C_t^j)^\top P_{t-}C_t^j+(C_t^j)^\top Q_t^j+Q_t^jC_t^j)$ by symmetry. Summing the last term over $j$ gives the diffusion contribution to $-\HH_{xx}^0$.

For the jump terms, differentiate $\mathcal I$ twice before evaluating at $\bx_{t-}$. By \eqref{eq:r} and \eqref{eq:Rprocess}, the gradient and Hessian of $\VV_t^e$ at $\bx_{t-}+c(t,\bx_{t-},\bu_t,e)$ are $p_{t-}+r_t(e)$ and $P_{t-}+R_t(e)$, respectively. Thus
\begin{align*}
 &D_x^2\big(\jumpop{t}{x}{c(t,x,\bu_t,e)}{e}\big)\big|_{x=\bx_{t-}}\\
 &\quad=(I+D_t(e))^\top(P_{t-}+R_t(e))(I+D_t(e))-D^2\VV_t^e(\bx_{t-})\\
 &\qquad-D^3\Phi_{t-}(\bx_{t-})[c(t,\bx_{t-},\bu_t,e),\cdot,\cdot]
          -D_t(e)^\top P_{t-}-P_{t-}D_t(e)\\
 &\qquad+r_t(e)\cdot c_{xx}(t,\bx_{t-},\bu_t,e).
\end{align*}
The compensator in the It\^o--Wentzell formula contributes
\[
 P_{t-}+R_t(e)-D^2\VV_t^e(\bx_{t-})
 -D^3\Phi_{t-}(\bx_{t-})[c(t,\bx_{t-},\bu_t,e),\cdot,\cdot]
\]
under the $\nu$-integral. By the minus sign in \eqref{eq:field}, subtracting the second derivative above leaves the negative of
\begin{equation}\label{eq:second-jump-algebra}
\begin{aligned}
 &(I+D_t(e))^\top(P_{t-}+R_t(e))(I+D_t(e))-(P_{t-}+R_t(e))\\
 &\quad-D_t(e)^\top P_{t-}-P_{t-}D_t(e)+r_t(e)\cdot c_{xx}(t,\bx_{t-},\bu_t,e)\\
 &=D_t(e)^\top(P_{t-}+R_t(e))D_t(e)+D_t(e)^\top R_t(e)+R_t(e)D_t(e)\\
 &\quad+r_t(e)\cdot c_{xx}(t,\bx_{t-},\bu_t,e).
\end{aligned}
\end{equation}
The integral of the last term is included in $\HH_{xx}^0$ in \eqref{eq:Hxx}. Combining the drift terms and using $\Phi_T=g$ proves \eqref{eq:second-adjoint}. The inhomogeneous term $\HH_{xx}^0$ is square integrable by Assumption~\ref{ass:classical-jump} and Proposition~\ref{prop:first}. Since $A_t,C_t^j,D_t(e)$ are bounded and $\nu(E)<\infty$, the generator is Lipschitz in $(P,Q,R)$. The standard $L^2$ estimate for the difference of two solutions gives uniqueness.
\end{proof}

Separating the terms in $P_{t-}$ and $R_t(e)$ in the $\nu$-integral in \eqref{eq:second-adjoint} gives exactly the two integrals in Tang and Li~\cite[p.~1458, (2.23)]{TangLi1994}. The use of $P_{t-}$ in place of $P_t$ does not change the time integral.

\begin{remark}\label{rem:scalar-jump-check}
In the scalar case, suppose that $c(t,\cdot,\bu_t,e)$ is affine near $\bx_{t-}$ for $\nu$-a.e. $e$. Then $c_{xx}(t,\bx_{t-},\bu_t,e)=0$ and \eqref{eq:second-jump-algebra} gives
\begin{align*}
 &(1+D_t(e))^2(P_{t-}+R_t(e))-(P_{t-}+R_t(e))-2D_t(e)P_{t-}\\
 &\qquad=D_t(e)^2(P_{t-}+R_t(e))+2D_t(e)R_t(e).
\end{align*}
Thus the jump contribution to the drift of $P$ is
\[
 -\int_E\big[D_t(e)^2(P_{t-}+R_t(e))+2D_t(e)R_t(e)\big]\nu(\mathrm de).
\]
\end{remark}

\begin{corollary}\label{cor:quadratic}
Under the hypotheses of Proposition~\ref{prop:second}, let $v\in U$. If $D^2\VV_t^e$ is invariant along the line segment joining
\[
 \bx_{t-}+c(t,\bx_{t-},\bu_t,e)\qquad\text{and}\qquad \bx_{t-}+c(t,\bx_{t-},v,e),
\]
then
\begin{equation}\label{eq:quadratic-jump}
 \mathcal R_t(e,v)=\frac12\ip{(P_{t-}+R_t(e))\delta c_t(e,v)}{\delta c_t(e,v)}.
\end{equation}
\end{corollary}
\begin{proof}
By \eqref{eq:Rprocess}, $D^2\VV_t^e\big(\bx_{t-}+c(t,\bx_{t-},\bu_t,e)\big)=P_{t-}+R_t(e)$. The result follows from \eqref{eq:integralremainder} since $\int_0^1(1-\theta)\,\mathrm d\theta=1/2$.
\end{proof}

\begin{remark}\label{rem:TangLiLQ}
For a fixed initial state, no terminal constraint and unit cost multiplier, our adjoint equations agree with Tang and Li~\cite[(2.22)--(2.23)]{TangLi1994}. If the Hessian condition in Corollary~\ref{cor:quadratic} holds for all $v\in U$, \eqref{eq:maximum} reduces to \cite[(2.37)]{TangLi1994}. For the quadratic value function and the associated Riccati equation with jumps, see Zhang, Dong and Meng~\cite{ZhangDongMeng2020}.
\end{remark}

We next apply our random field approach to the linear--quadratic optimal control problem. Although Assumption~\ref{ass:classical-jump} need not hold in this case, we can construct the conditional cost field directly and use its quadratic structure to recover the maximum condition of Tang and Li~\cite[(2.37)]{TangLi1994}.

\begin{proposition}\label{prop:LQ}
Let Assumptions~\ref{ass:measurability} and~\ref{ass:basic} be satisfied. Suppose $b,\sigma^j,c$ are affine in $(x,v)$ and $f$ is quadratic in $(x,v)$, with bounded predictable coefficients, uniformly in $e$ for $c$. Assume the quadratic terminal cost $g$ has bounded $\F_T$-measurable coefficients. Let $(\bx,\bu)$ be optimal with adjoints satisfying \eqref{eq:first-adjoint} and \eqref{eq:second-adjoint}. Then, outside one predictable $m_0$-null set,
\[
 \Delta\HH_t(v)+\tfrac12\sum_j\ip{P_{t-}\delta\sigma_t^j(v)}{\delta\sigma_t^j(v)}
 +\tfrac12\int_E\ip{(P_{t-}+R_t(e))\delta c_t(e,v)}{\delta c_t(e,v)}\nu(\mathrm de)\ge0,\quad v\in U.
\]
\end{proposition}
\begin{proof}
\setlength{\abovedisplayskip}{4.142pt}
\setlength{\belowdisplayskip}{4.142pt}
Since $\HH_{xx}^0=f_{xx}^0$, both adjoint equations are linear with bounded coefficient matrices. By \eqref{eq:admissible} and the state estimates, the terminal values and inhomogeneous terms are square integrable. In particular, $|f_x^0|\le C(1+|\bx_{t-}|+|\bu_t|)$, though $f_x^0$ need not be bounded. The contraction argument in the proof of Tang and Li~\cite[Lemma~2.4]{TangLi1994} still applies. Square integrability makes the map in their equation~(2.16) well defined, and the inhomogeneous terms cancel in the difference estimate. Thus both equations have unique square-integrable solutions.

The difference $Z_s=X_s^{t,x;\bu}-\bx_s$ solves the homogeneous equation with coefficients $A,C^j,D$ and initial condition $Z_t=x-\bx_t$. The drift of $\ip pZ+\tfrac12\ip{PZ}Z$ is $-\ip{f_x^0}{Z_-}-\tfrac12\ip{f_{xx}^0 Z_-}{Z_-}$. Taking conditional expectations in view of \eqref{eq:continuation} gives
\[
 \Phi_t(x)=\Phi_t(\bx_t)+\ip{p_t}{x-\bx_t}+\tfrac12\ip{P_t(x-\bx_t)}{x-\bx_t}.
\]
By \eqref{eq:admissible}, the state estimates and the quadratic growth of $f$ and $g$, the total cost is square integrable. By \eqref{eq:continuation}, $\Phi_t(\bx_t)+\int_0^t f^0(s,\bx_{s-})\,\mathrm ds$ is the martingale of conditional expectations of this cost. Transposing \eqref{eq:second-adjoint} and using uniqueness shows that $P,Q^j$ and $R$ are symmetric. Take the displayed polynomial as a version of $\Phi_t(x)$. By martingale representation and the product rule, its coefficients are semimartingales with predictable Poisson integrands. These integrands define the coefficients of $K_t(x,e)$. Since the quadratic part of $\Phi_t(x)$ is $\tfrac12\ip{P_t x}x$, that of $K_t(x,e)$ is $\tfrac12\ip{R_t(e)x}x$ by \eqref{eq:second-adjoint}. Thus $D^2K_t(x,e)=R_t(e)$ for all $x$ outside a single $m_J$-null set. Hence $D^2\VV_t^e=P_{t-}+R_t(e)$ and \eqref{eq:quadratic-jump} follows.

Write $\Lambda_t(v)$ for the left side of the stated inequality. For admissible $u$ with bounded $u-\bu$, put $Z=X^u-\bx$. The jump correction to $\tfrac12\ip{PZ}Z$ is $\ip{RZ_-}w+\tfrac12\ip{(P_-+R)w}w$, where $w=DZ_-+\delta c_t(e,u_t)$. Evaluating the field along $X^u$ and adding the running cost gives
\[
\begin{aligned}
 J(u)-J(\bu)&=\E\int_0^T[\Lambda_t(u_t)+\ip{\beta_t(u_t)}{Z_{t-}}]\dt,\\
 \beta_t(v)&=f_x(t,\bx_{t-},v)-f_x^0+P_{t-}\delta b_t(v)+\textstyle\sum_j[(C_t^j)^\top P_{t-}+Q_t^j]\delta\sigma_t^j(v)\\
 &\quad+\textstyle\int_E[D_t(e)^\top(P_{t-}+R_t(e))+R_t(e)]\delta c_t(e,v)\nu(\mathrm de).
\end{aligned}
\]
Here $\beta(u)\in L^2(m_0)$ since the increments of $b,\sigma,c,f_x$ are bounded. In both calculations $\E\sup_s|Z_s|^4<\infty$, so the products have integrable suprema and the drifts are integrable.

For a partition $\pi$ of $[0,T]$, let $u^i=u$ on $I_i=(t_i,t_{i+1}]$ and $u^i=\bu$ elsewhere, as in the proof of Lemma~\ref{lem:localize}. Since $\Lambda_t(\bu_t)=0$ and $\beta_t(\bu_t)=0$, summing the cost differences and using optimality gives
\[
 0\le \E\int_0^T\Lambda_t(u_t)\dt+
 \sum_i\E\int_{I_i}\ip{\beta_t(u_t)}{X^{u^i}_{t-}-\bx_{t-}}\dt.
\]
By Cauchy--Schwarz and \eqref{eq:correct-spike-estimate} with $p=2$, the absolute value of the second term is at most $C\|\beta(u)\|_{L^2(m_0)}(\sum_i|I_i|^2)^{1/2}$, which tends to zero with $|\pi|$. Thus $\E\int_0^T\Lambda_t(u_t)\dt\ge0$.

Fix $v\in U$ and $k\in\mathbb N$. Take $u_t=v$ on the predictable set $\{\Lambda_t(v)<0,\ |\bu_t|\le k\}$ and $u_t=\bu_t$ elsewhere. Since $u$ differs from $\bu$ only on this set, it satisfies \eqref{eq:admissible} and $|u_t-\bu_t|\le |v|+k$, even if $\bu$ is unbounded. The integral inequality forces this set to be null. Taking the union over $k$ and a countable dense subset of $U$ gives the assertion by continuity in $v$. For $b=\sigma=0$, the integrand in \eqref{eq:pure-jump-MP} is $\ip{r_t(e)}{\delta c_t(e,v)}$ plus \eqref{eq:quadratic-jump}.
\end{proof}

\section{Consequences of the maximum principle}\label{sec:consequences}

\subsection{The local form of the maximum principle}\label{sec:convex}
For a convex control domain, \eqref{eq:maximum} yields a first-order variational inequality. For diffusions, Yong and Zhou~\cite[Chapter~3, (3.10) and (3.26)]{YongZhou1999} use the maximization convention.

\begin{corollary}\label{cor:convexlimit}
Suppose that the hypotheses of Theorem~\ref{thm:maximum} hold and that $U$ is convex. Assume that $b,\sigma,f$ and $c$ admit $C^1$ extensions in $u$ to an open neighborhood of $U$, with $c$ taking values in $L^2(E,\nu;\R^n)$. The derivatives in $u$ are assumed jointly measurable and bounded on bounded sets of $(x,u)$, uniformly in $(t,\omega)$, with the $L^2(E,\nu)$ norm for each column of $c_u$. Then, $m_0$-almost everywhere,
\begin{equation}\label{eq:convexMP}
 \min_{v\in U}\ip{\HH_u^0}{v-\bu_t}=0,
\end{equation}
where
\[
\begin{aligned}
 \HH_u^0&=\HH_u(t,\bx_{t-},\bu_t,p_{t-},q_t,r_t)\\
 &=f_u+b_u^{\top}p_{t-}+\sum_j(\sigma_u^j)^{\top}q_t^j
       +\int_E c_u(e)^{\top}r_t(e)\nu(\mathrm de).
\end{aligned}
\]
All coefficient derivatives are evaluated at $(t,\bx_{t-},\bu_t)$. The last term pairs each column of $c_u$ with $r_t$ in $L^2(E,\nu;\R^n)$.
\end{corollary}

\begin{proof}
Fix $(t,\omega)$ such that \eqref{eq:maximum} holds for all $v\in U$, the differentiability assumptions hold and $r_t\in L^2(E,\nu;\R^n)$. By \eqref{eq:local-field-norm}, Proposition~\ref{prop:local-moments}, Lemma~\ref{lem:local-evaluation} and Fubini's theorem, we may assume, for every integer $R\ge1$,
\[
 \int_E\|\VV_t^e\|_{C^2(B_R)}^2\nu(\mathrm de)<\infty,\qquad
 \sup_y|\VV_t^e(y)|\le M:=3(1+T)L_*\quad\text{for $\nu$-a.e. }e.
\]

For $v\in U$ and $0<\theta\le1$, convexity gives $v_\theta=\bu_t+\theta(v-\bu_t)\in U$. Differentiability gives $\delta c_t(\cdot,v_\theta)/\theta\to c_u(v-\bu_t)$ in $L^2(E,\nu;\R^n)$. Pairing with $r_t$ in \eqref{eq:H}, we obtain
\[
 \frac{\Delta\HH_t(v_\theta)}{\theta}\longrightarrow\ip{\HH_u^0}{v-\bu_t},
 \qquad \sum_j|\delta\sigma_t^j(v_\theta)|+\|\delta c_t(\cdot,v_\theta)\|_{2,\nu}=O(\theta).
\]

We show that the integral of the jump remainder is $o(\theta)$. Choose an integer $R>|\bx_{t-}|+L_*+1$ and set $A(e)=2M+\sup_{y\in B_R}(|D\VV_t^e(y)|+|D^2\VV_t^e(y)|)$. Then $A\in L^2(E,\nu)$. Since $|c(t,\bx_{t-},\bu_t,e)|\le L_*$, the segment joining $\bx_{t-}+c(t,\bx_{t-},\bu_t,e)$ and $\bx_{t-}+c(t,\bx_{t-},v_\theta,e)$ lies in $B_R$ whenever $|\delta c_t(e,v_\theta)|\le1$. Use \eqref{eq:integralremainder} in this case and \eqref{eq:remainder} with the bound $M$ otherwise. In either case,
\[
 |\mathcal R_t(e,v_\theta)|
 \le A(e)|\delta c_t(e,v_\theta)|\min\{1,|\delta c_t(e,v_\theta)|\}.
\]
By the Cauchy--Schwarz inequality,
\[
 \frac1\theta\int_E|\mathcal R_t(e,v_\theta)|\nu(\mathrm de)
 \le \frac{\|\delta c_t(\cdot,v_\theta)\|_{2,\nu}}{\theta}
     \big\|A\min\{1,|\delta c_t(\cdot,v_\theta)|\}\big\|_{2,\nu}\longrightarrow0.
\]
The first factor is bounded. For any $a>0$, the second is at most
$a\|\delta c_t(\cdot,v_\theta)\|_{2,\nu}+\|A\one_{\{A>a\}}\|_{2,\nu}$. Let $\theta\downarrow0$ and then $a\uparrow\infty$.

The quadratic term in $\delta\sigma$ is $O(\theta^2)$. Divide \eqref{eq:intro-main} at $v_\theta$ by $\theta$ and let $\theta\downarrow0$. This gives $\ip{\HH_u^0}{v-\bu_t}\ge0$ for all $v\in U$. Equality holds at $v=\bu_t$, proving \eqref{eq:convexMP}.
\end{proof}

\subsection{A sufficient condition for optimality}\label{sec:sufficient}
By \eqref{eq:algebra} and \eqref{eq:maximum}, the maximum condition requires $\diffG{t}{\bx_{t-}}{v}\ge0$ for all $v\in U$. Requiring the inequality for every state $x$ gives a sufficient condition.

\begin{corollary}\label{cor:verification}
Let $\bu\in\mathcal U_{\mathrm{ad}}$ and let Assumptions~\ref{ass:measurability}, \ref{ass:basic} and~\ref{ass:classical-jump} be satisfied for $\bu$. Suppose that, outside a single $m_0$-null set,
\begin{equation}\label{eq:global-generator-sign}
 \diffG{t}{x}{v}\ge0
 \qquad\text{for all }x\in\R^n,\quad v\in U.
\end{equation}
Then $\bu$ is optimal.
\end{corollary}
\begin{proof}
Fix $u\in\mathcal U_{\mathrm{ad}}$. Since the exceptional set in \eqref{eq:global-generator-sign} is independent of $(x,v)$, we may substitute $(X_{t-}^u,u_t)$ for $(x,v)$. Theorem~\ref{thm:identity} gives
\[
 J(u)-J(\bu)=\E\int_0^T
 \diffG{t}{X_{t-}^u}{u_t}\dt\ge0.\qedhere
\]
\end{proof}

It suffices to check \eqref{eq:global-generator-sign} at $(X_{t-}^u,u_t)$ for each admissible $u$, allowing the $m_0$-null set to depend on $u$.

For sufficient maximum principles, see Framstad, {\O}ksendal and Sulem~\cite{FramstadOksendalSulem2004} for jump diffusions (see \cite{FramstadErrata2005} for the correction to Example~4.2) and {\O}ksendal and Sulem~\cite{OksendalSulem} for forward--backward systems with jumps.

\section{Counterexamples and applications}\label{sec:examples}

The first two examples show why the maximum condition must retain the exact remainder and use the random field immediately after the jump. We then apply the condition to a nonlinear system and a credit contract. In each example $E$ is a singleton and $\widetilde N_t=N_t-\nu(E)t$. We omit the mark and use the parameters specified in each example.

\subsection{Failure of the quadratic approximation}\label{subsec:cubic-counterexample}
The terminal cost vanishes at both reachable states, but its second derivative at the initial state is negative.

Let $W$ be a scalar Brownian motion and $N$ an independent Poisson process of unit intensity. Take $U=\{0,1\}$ and choose $\chi\in C_c^\infty(\R)$ with $0\le\chi\le1$ and $\chi=1$ on a neighborhood of $[0,1]$. Set
\begin{equation}\label{eq:cubic-data}
 \begin{aligned}
 \beta(x)&=\chi(x)x(x-1)(x-\tfrac12),&
 \varsigma(x)&=\chi(x)x(x-1),\\
 \gamma(x)&=\chi(x)(1-x)^2,&
 g(x)&=-\chi(x)\sin^2(\pi x).
 \end{aligned}
\end{equation}
Consider
\begin{align}
 \mathrm dX_t^u&=\beta(X_{t-}^u)\dt+\varsigma(X_{t-}^u)\mathrm dW_t
                  +u_t\gamma(X_{t-}^u)\mathrm dN_t,
 \qquad X_0^u=0,\label{eq:cubic-state}\\
 J(u)&=\E\left[g(X_T^u)+\int_0^T u_t^2\dt\right].\label{eq:cubic-cost}
\end{align}
Since $\mathrm dN_t=\mathrm d\widetilde N_t+\dt$, the coefficients in \eqref{eq:state} are
\begin{equation}\label{eq:cubic-compensated}
 b(x,u)=\beta(x)+u\gamma(x),\qquad
 \sigma(x,u)=\varsigma(x),\qquad c(x,u)=u\gamma(x),\qquad f(x,u)=u^2.
\end{equation}

\begin{proposition}\label{prop:cubic-counterexample}
For the model \eqref{eq:cubic-data}--\eqref{eq:cubic-compensated}, Assumptions~\ref{ass:measurability}, \ref{ass:basic} and~\ref{ass:classical-jump} are satisfied at $\bar u=0$. For every admissible control the state takes values in $\{0,1\}$, and $\bar u=0$ is the unique optimal control up to $m_0$-null sets. Along $\bar X=0$,
\begin{equation}\label{eq:cubic-adjoints}
 p=q=r=0,\qquad P_t=-2\pi^2e^{2(T-t)},\qquad Q=R=0.
\end{equation}
For $v=1$, we have
\begin{align}
\Delta\HH_t(1)+\mathcal R_t(1)&=1,\label{eq:cubic-exact}\\
 \Delta\HH_t(1)+\tfrac12(P_{t-}+R_t)(\delta c_t(1))^2
 &=1-\pi^2e^{2(T-t)}<0.\label{eq:cubic-false}
\end{align}
\end{proposition}
\begin{proof}
\emph{Step 1. Verification of the assumptions and optimality.}
The coefficients in \eqref{eq:cubic-compensated} and $g$ are smooth and bounded, with bounded spatial derivatives of all orders. Under $\bar u=0$,
\[
 b^0=\beta,\qquad \sigma^0=\varsigma,\qquad c^0=f^0=0,
 \qquad \varphi(x)=x.
\]
Hence Assumptions~\ref{ass:measurability}, \ref{ass:basic} and~\ref{ass:classical-jump} are satisfied. For either control value the coefficients are globally Lipschitz in $x$, and
\[
 \beta(0)=\beta(1)=\varsigma(0)=\varsigma(1)=0,
 \qquad \gamma(0)=1,\qquad\gamma(1)=0.
\]
Put $\tau=\inf\{t\in(0,T]:u_t\Delta N_t=1\}$, with $\inf\varnothing=\infty$. The first jump at which $u_t=1$ takes the state from zero to one, where it stays. Indeed, $\one_{\{\tau\le t\}}$ solves \eqref{eq:cubic-state}. By pathwise uniqueness,
\[
 X_t^u=\one_{\{\tau\le t\}},\qquad
 g(X_T^u)=0,\qquad
 J(u)=\E\int_0^T u_t^2\dt\ge0.
\]
Equality holds if and only if $u=0$ $m_0$-almost everywhere.

\emph{Step 2. Computation of the Hessian.}
Under $\bu=0$ the running cost vanishes. Independence of future Brownian increments from $\F_t$ and \eqref{eq:continuation} give
\[
 \Phi_t(x)=\E\big[g(X_T^{t,x;0})\big].
\]
This deterministic function satisfies the backward Kolmogorov equation
\[
 \partial_t\Phi_t(x)+\beta(x)D\Phi_t(x)
      +\tfrac12\varsigma(x)^2D^2\Phi_t(x)=0,
 \qquad\Phi_T=g.
\]
Thus $(\Phi,0,0)$ solves \eqref{eq:field}. Since $0$ and $1$ are absorbing under $\bu=0$, $\Phi_t(0)=\Phi_t(1)=0$.

Put $H_{t,s}=D_xX_s^{t,x;0}|_{x=0}$ for $t\le s\le T$. By \eqref{eq:cubic-data},
\[
 \beta'(0)=\tfrac12,\qquad\varsigma'(0)=-1,
 \qquad g'(0)=0,\qquad g''(0)=-2\pi^2.
\]
Differentiating with respect to the initial state gives
\begin{equation}\label{eq:cubic-variation}
 \mathrm dH_{t,s}=\tfrac12H_{t,s}\,\mathrm ds-H_{t,s}\,\mathrm dW_s,
 \qquad H_{t,t}=1,
 \qquad H_{t,s}=e^{-(W_s-W_t)}.
\end{equation}
The estimates \eqref{eq:forward-uniform-moments} on $[t,T]$ and the bounded derivatives of $g$ justify differentiating under the expectation. Hence
\begin{align*}
 D\Phi_t(0)&=g'(0)\E H_{t,T}=0,\\
 D^2\Phi_t(0)
 &=\E\left[g''(0)H_{t,T}^2
       +g'(0)D_x^2X_T^{t,x;0}|_{x=0}\right]\\
 &=-2\pi^2\E e^{-2(W_T-W_t)}
  =-2\pi^2e^{2(T-t)}.
\end{align*}
Since $\sigma^0(0)=c^0(0)=0$ and $\Psi=K=0$, \eqref{eq:pP}--\eqref{eq:r} and \eqref{eq:Q}--\eqref{eq:Rprocess} yield \eqref{eq:cubic-adjoints}.

\emph{Step 3. Evaluation of the jump term.}
At $x=0$, \eqref{eq:cubic-compensated} gives
\[
 \delta b_t(1)=1,\qquad\delta\sigma_t(1)=0,
 \qquad\delta c_t(1)=1,\qquad\delta f_t(1)=1.
\]
Since $\Phi_t(0)=\Phi_t(1)=D\Phi_t(0)=0$ and $K=0$, \eqref{eq:Hinc} and \eqref{eq:remainder} give
\[
 \Delta\HH_t(1)=1,\qquad
 \mathcal R_t(1)=\Phi_t(1)-\Phi_t(0)-D\Phi_t(0)=0.
\]
This proves \eqref{eq:cubic-exact}. Substituting \eqref{eq:cubic-adjoints} gives \eqref{eq:cubic-false}.
\end{proof}

\paragraph{Comparison with Tang and Li~\cite{TangLi1994}.}
We now check the multiplier conditions in \cite[Theorem~2.1, pp.~1459--1460]{TangLi1994} in a simpler model, using the notation and equation numbers of that paper. Take $T=1$, $U=\{0,1\}$ and a unit-rate Poisson process. In (1.3) take $f(y,x)=y$ and $Q=\{0\}$, so $X_0=0$. Let
\[
 \mathrm dX_t=u_t\dt+u_t\,\mathrm d\widetilde N_t=u_t\,\mathrm dN_t,
 \qquad g(x,u)=u^2,\qquad h(y,x)=\frac{\cos(2\pi x)-1}{2\pi}.
\]
These data satisfy Assumptions~1 and~2 of \cite{TangLi1994}, with $|h_x|\le1$ and $|h_{xx}|\le2\pi$. Since $X_1=\int_0^1u_t\,\mathrm dN_t$ is integer-valued, $h(0,X_1)=0$ for every admissible $u$. Hence $\bu=0$ is optimal.

Let $\lambda$ and $\mu$ be the cost and constraint multipliers. Since $f_x=h_x(0,0)=0$ and $H_x=0$, (2.35) and (2.22) give $p(1)=0$ and $p=q=r=0$. As $h_y=0$ and $f_y=1$, (2.35) also gives $0=p(0)=-\mu$. Hence (2.34) and $\lambda\ge0$ imply $\lambda=1$, and (2.38) holds. By (2.36) and (2.23), $P_t=h_{xx}(0,0)=-2\pi$ and $Q_t=R_t=0$. For $v=1$, the left-hand side of (2.37) is
\[
 1+\tfrac12(P_{t-}+R_t)=1-\pi<0.
\]
Thus no admissible choice of multipliers satisfies (2.37). In our notation $\Phi_t(x)=h(0,x)$ and $K=0$, so the remainder in \eqref{eq:maximum} is $h(0,1)-h(0,0)-h_x(0,0)=0$. Thus the left-hand side of \eqref{eq:maximum} equals $1$ at $v=1$ and $0$ at $v=0$.

\subsection{The effect of the jump of the random field}\label{subsec:prejump-counterexample}
Although $\VV_t=\Phi_{t-}+K_t$ is quadratic on $[0,1]$, using $\Phi_{t-}$ in \eqref{eq:remainder} can reverse the variational inequality. The process $R_t$ in the second-order adjoint equation already appears in Tang and Li~\cite[(2.37)]{TangLi1994}.

Let $N$ be a Poisson process of intensity $\lambda>0$. For $U=\{0,1\}$ and $X_0^u=0$, consider
\[
 \mathrm dX_t^u=\lambda u_t\dt+u_t\mathrm d\widetilde N_t=u_t\mathrm dN_t,
 \qquad f=0.
\]
Choose a nonnegative $\chi\in C_c^\infty(\R)$ equal to one on an open neighborhood of $[0,1]$, and put $\ell(x)=x^2\chi(x)/2$. Set
\begin{equation}\label{eq:sign-switch-terminal}
 g(\omega,x)=\xi_T(\omega)\ell(x),\qquad
 \xi_T=1-2\one_{\{N_T=0\}}.
\end{equation}
We minimize $J(u)=\E[g(X_T^u)]$ over all admissible controls.

\begin{proposition}\label{prop:prejump-counterexample}
Assumptions~\ref{ass:measurability}, \ref{ass:basic} and~\ref{ass:classical-jump} are satisfied for $\bu=0$, and $(\bx,\bu)=(0,0)$ is an optimal pair. Moreover,
\[
 p=q=r=0,\qquad P_{t-}+R_t=1,\qquad
\Delta\HH_t(1)=0,\qquad \mathcal R_t(1)=\tfrac12,
 \qquad m_0\{P_{t-}<0\}>0.
\]
\end{proposition}
\begin{proof}
\emph{Step 1. Optimality.}
If $N_T=0$, then $X_T^u=0$ and $g(X_T^u)=0$. Otherwise $g(X_T^u)=\ell(X_T^u)\ge0$. Hence $J(u)\ge J(0)=0$ for all admissible $u$.

\emph{Step 2. Computation of the random field and its jump.}
By independence of future increments of $N$ from $\F_t$, the martingale $\xi_t=\E[\xi_T\mid\F_t]$ satisfies
\begin{align}
 \xi_t&=1-2\one_{\{N_t=0\}}e^{-\lambda(T-t)},\notag\\
 \mathrm d\xi_t&=\vartheta_t\mathrm d\widetilde N_t,
 &\vartheta_t&=2\one_{\{N_{t-}=0\}}e^{-\lambda(T-t)}.\label{eq:sign-switch-martingale}
\end{align}
Under $\bar u=0$, the state remains constant. By \eqref{eq:continuation} and \eqref{eq:sign-switch-martingale},
\[
 \Phi_t(x)=\xi_t\ell(x),\qquad K_t(x)=\vartheta_t\ell(x),\qquad\Psi=0.
\]
Assumptions~\ref{ass:measurability}, \ref{ass:basic} and~\ref{ass:classical-jump} are satisfied since the jump map is the identity and $g$ takes only the values $\pm\ell$ in $C_c^\infty(\R)$.

\emph{Step 3. The effect of omitting the Poisson integrand.}
Since $\ell(0)=\ell'(0)=0$ and $\ell''(0)=1$, we have $p=q=r=0$ and $P_{t-}=\xi_{t-}$. Since $c(t,0,0)=0$, \eqref{eq:Rprocess} gives $R_t=D^2K_t(0)=\vartheta_t$. Thus
\[
 \VV_t=(\xi_{t-}+\vartheta_t)\ell=\ell,\qquad P_{t-}+R_t=1.
\]
For $v=1$, $\Delta\HH_t(1)=0$ and \eqref{eq:remainder} gives $\mathcal R_t(1)=\ell(1)-\ell(0)-\ell'(0)=1/2$. Hence the left-hand side of \eqref{eq:intro-main} equals $\lambda/2>0$.

Replacing $\VV_t$ by $\Phi_{t-}$ in \eqref{eq:remainder} and multiplying by $\lambda$ gives
\[
 \lambda\big[\Phi_{t-}(1)-\Phi_{t-}(0)-D\Phi_{t-}(0)\big]
   =\frac{\lambda \xi_{t-}}2,
\]
which is negative on the predictable set
\begin{equation}\label{eq:false-prejump-set}
 \{(t,\omega):N_{t-}=0,\quad
       \max(0,T-\log(2)/\lambda)<t<T\}.
\end{equation}
Since $\PP(N_{t-}=0)=e^{-\lambda t}$, this set has positive $m_0$-measure. Thus omitting $K_t$ here amounts to replacing $P_{t-}+R_t$ by $P_{t-}$ and violates the variational inequality.
\end{proof}

\paragraph{A state-dependent jump coefficient.}
The same sign reversal occurs when the jump coefficient depends on the state and is nonzero along $\bx$ before the first jump. Choose $h_0>0$ such that $\chi=1$ on $[0,1+h_0]$ and take $0<a<1$. Retain $X_0^u=0$, $f=0$ and $\bu=0$, and set
\[
 \mathrm dX_t^u=\one_{\{N_{t-}=0\}}(h_0+a\tanh X_{t-}^u+u_t)\,\mathrm dN_t,
 \qquad
 g(x)=\begin{cases}
 -\ell(x),&N_T=0,\\
 \ell(x-h_0),&N_T\ge1.
 \end{cases}
\]
The compensated drift is $b=\lambda c$. Under $\bu=0$ the jump map before the first jump is $\varphi(x)=x+h_0+a\tanh x$. Since $\varphi'\ge1$ and $|\varphi(x)-x|\le h_0+a$, and the map is the identity thereafter, Assumptions~\ref{ass:measurability}, \ref{ass:basic} and~\ref{ass:classical-jump} are satisfied. Let $\tau$ be the first jump time. On $\{\tau\le T\}$, the state jumps to $h_0+u_\tau$ and remains there. The terminal cost is then $\ell(u_\tau)\ge0$ and is zero if no jump occurs. Hence $\bu=0$ is optimal.

On $\{N_{t-}=0\}$, put $w_t=e^{-\lambda(T-t)}$. Conditioning on whether a jump occurs by $T$ gives
\[
 \Phi_{t-}(x)=-w_t\ell(x)+(1-w_t)\ell(\varphi(x)-h_0),
 \qquad \VV_t(x)=\ell(x-h_0).
\]
After the first jump the state is fixed, so $\VV_\tau(x)=\ell(x-h_0)$ on $\{\tau\le T\}$. By compensation and spatial continuity this identity holds for all $x$, $m_0$-a.e. on $\{N_{t-}=0\}$. For $v=1$, the drift and compensator terms cancel, giving
\[
\diffG{t}{\bx_{t-}}{1}=\lambda[\VV_t(h_0+1)-\VV_t(h_0)]=\lambda/2.
\]
Replacing $\VV_t$ by $\Phi_{t-}$ in this difference gives, on $\{N_{t-}=0\}$,
\[
 \lambda[\Phi_{t-}(h_0+1)-\Phi_{t-}(h_0)]\longrightarrow
 -\lambda[\ell(h_0+1)-\ell(h_0)]=-\lambda(h_0+\tfrac12)
\]
as $t\uparrow T$. It is therefore negative on $\{N_{t-}=0,\ T-\delta<t<T\}$ for some $\delta>0$, a set of positive $m_0$-measure.

\subsection{A nonlinear system with a nonconvex control domain}\label{subsec:state-dependent}

We give separate conditions for a spike variation to lower the cost and for the reference control to be optimal. Let $W$ be a scalar Brownian motion and $N$ an independent Poisson process of intensity $\lambda>0$. Take $U=\{0,1\}$, $\kappa,\varrho>0$, $\sigma\in\R$ and $\gamma\in\R\setminus\{0\}$. Set
\begin{equation}
 \zeta_t=\operatorname{arsinh}\!\left(e^{\kappa(T-t)}\sinh|\gamma|\right),
\end{equation}
and choose $R_\chi>\zeta_0+1$. Let $\chi\in C_c^\infty(\R)$ be even, with $0\le\chi\le1$ and $\chi=1$ on $[-R_\chi,R_\chi]$. For $M\ge0$, put
\begin{equation}\label{eq:state-dependent-terminal}
 g_M(x)=\chi(x)\left(\frac{x^2}{2}-M\frac{x^4}{1+x^4}\right).
\end{equation}
Consider the controlled system and cost functional
\begin{align}
 \mathrm dX_t^u={}&\big[\kappa\tanh(X_{t-}^u)+(u_t-1)\big]\dt
       +\sigma(u_t-1)\mathrm dW_t
       +\gamma(u_t-1)\mathrm d\widetilde N_t,
       \qquad X_0^u=0,\label{eq:state-dependent-state}\\
 J(u)={}&\E\left[g_M(X_T^u)+\frac{\varrho}{2}
                 \int_0^T(1-u_t)^2\dt\right].\label{eq:state-dependent-cost}
\end{align}

Under $\bu\equiv1$, the solution starting from $x$ at time $t$ has terminal state
\begin{equation}\label{eq:state-dependent-flow}
 F_{t,T}(x)=\operatorname{arsinh}\!\left(e^{\kappa(T-t)}\sinh x\right).
\end{equation}
Since $|F_{t,T}(\pm\gamma)|=\zeta_t\le\zeta_0$, the cutoff equals one near $0$ and $F_{t,T}(\pm\gamma)$.

\begin{proposition}\label{prop:state-dependent}
Consider \eqref{eq:state-dependent-state}--\eqref{eq:state-dependent-cost} with terminal cost \eqref{eq:state-dependent-terminal} and $\bu\equiv1$.
\begin{enumerate}[label=(\roman*)]
\item Assumptions~\ref{ass:measurability}, \ref{ass:basic} and~\ref{ass:classical-jump} are satisfied for $\bu$. The triple
\begin{equation}\label{eq:state-dependent-field}
 \Phi_t(x)=g_M(F_{t,T}(x)),\qquad \Psi_t(x)=0,\qquad K_t(x)=0
\end{equation}
solves \eqref{eq:field} and satisfies \eqref{eq:continuation}. Along $\bx\equiv0$,
\begin{align}
\Delta\HH_t(0)+\tfrac12P_{t-}(\delta\sigma_t(0))^2
   &=\frac{\varrho}{2}+\frac{\sigma^2}{2}e^{2\kappa(T-t)},\label{eq:state-dependent-C}\\
 \mathcal R_t(0)&=\frac{\zeta_t^2}{2}-M\frac{\zeta_t^4}{1+\zeta_t^4}.\label{eq:state-dependent-J}
\end{align}
Consequently,
\begin{equation}\label{eq:state-dependent-A}
 \diffG{t}{0}{0}=\frac{\varrho}{2}+\frac{\sigma^2}{2}e^{2\kappa(T-t)}
       +\lambda\left(\frac{\zeta_t^2}{2}-M\frac{\zeta_t^4}{1+\zeta_t^4}\right).
\end{equation}

\item Fix $0\le t<T$. Let $u^{t,\varepsilon}$ be zero on $(t,t+\varepsilon]$ and one elsewhere, where $0<\varepsilon\le T-t$. Then, as $\varepsilon\downarrow0$,
\begin{equation}\label{eq:state-dependent-spike}
J(u^{t,\varepsilon})-J(\bar u)=\diffG{t}{0}{0}\varepsilon+o(\varepsilon).
\end{equation}
In particular, if
\begin{equation}\label{eq:state-dependent-threshold}
 M>\frac{(1+\zeta_t^4)
       \big(\varrho+\sigma^2e^{2\kappa(T-t)}+\lambda\zeta_t^2\big)}
             {2\lambda\zeta_t^4},
\end{equation}
then $\bu\equiv1$ is not optimal.

\item Put
\begin{equation}\label{eq:state-dependent-L}
\begin{aligned}
 L_M&=\sup_{(s,x)\in[0,T]\times\R}
       \left|\diffG{s}{x}{0}-\tfrac{\varrho}{2}\right|,\\
 \diffG{s}{x}{0}&=\tfrac{\varrho}{2}-D\Phi_s(x)+\tfrac{\sigma^2}{2}D^2\Phi_s(x)
       +\lambda\big[\Phi_s(x-\gamma)-\Phi_s(x)+\gamma D\Phi_s(x)\big].
\end{aligned}
\end{equation}
Then $L_M$ is finite and independent of $\varrho$. If $\varrho>2L_M$, $\bu\equiv1$ is the unique optimal control up to $m_0$-null sets.
\end{enumerate}
\end{proposition}

\begin{proof}
\emph{Step 1. The flow and the conditional expected cost.}
All coefficients in \eqref{eq:state-dependent-state} are bounded and globally Lipschitz in $x$. Under $\bu\equiv1$, $b^0(x)=\kappa\tanh x$, $\sigma^0=c^0=f^0=0$ and $\varphi(x)=x$. Since $g_M\in C_c^\infty(\R)$, Assumptions~\ref{ass:measurability}, \ref{ass:basic} and~\ref{ass:classical-jump} are satisfied. Along the flow under $\bu$, $\mathrm d(\sinh X_s)/\mathrm ds=\kappa\sinh X_s$, which gives \eqref{eq:state-dependent-flow}. By \eqref{eq:continuation}, $\Phi_t(x)=g_M(F_{t,T}(x))$. Direct differentiation yields
\begin{equation}\label{eq:state-dependent-transport}
 \partial_t\Phi_t(x)+\kappa\tanh(x)D\Phi_t(x)=0,
       \qquad \Phi_T=g_M.
\end{equation}
Thus \eqref{eq:state-dependent-field} solves \eqref{eq:field}.

Since $|F_{t,T}(x)|\ge|x|$, the supports of $\Phi_t$ lie in a common compact interval. Smoothness of the flow gives, for every integer $r\ge0$,
\[
 \sup_{t\le T}\|\Phi_t\|_{C_b^r}<\infty.
\]

\emph{Step 2. Expansion of the cost functional under a spike variation.}
Since $g_M'(0)=0$, $g_M''(0)=1$ and $DF_{t,T}(0)=e^{\kappa(T-t)}$,
\begin{equation}
 D\Phi_t(0)=0,\qquad D^2\Phi_t(0)=e^{2\kappa(T-t)}.
\end{equation}
Along $\bx=0$ we have $p=q=r=0$, $P_t=e^{2\kappa(T-t)}$ and $Q=R=0$. For $v=0$ the increments of the drift, diffusion and jump coefficients are $-1,-\sigma,-\gamma$, respectively. Since the running cost increases by $\varrho/2$, \eqref{eq:Hinc} gives \eqref{eq:state-dependent-C}. By \eqref{eq:remainder},
\[
 \mathcal R_t(0)=\Phi_t(-\gamma)-\Phi_t(0)+\gamma D\Phi_t(0)=g_M(F_{t,T}(-\gamma)).
\]
This proves \eqref{eq:state-dependent-J} since $|F_{t,T}(-\gamma)|=\zeta_t$. Now \eqref{eq:algebra} gives \eqref{eq:state-dependent-A}.

Evaluating \eqref{eq:diffop} at $v=0$ gives \eqref{eq:state-dependent-L}. The jump increment is $-\gamma$, so the compensator contributes $+\lambda\gamma D\Phi_s(x)$. For $X=X^{u^{t,\varepsilon}}$, Theorem~\ref{thm:identity} gives
\[
 J(u^{t,\varepsilon})-J(\bu)=\E\int_t^{t+\varepsilon}\diffG{s}{X_{s-}}{0}\,\mathrm ds.
\]
We have $X_t=0$. For $0<\varepsilon\le\min\{1,T-t\}$, the bounded drift, Doob's inequality and the two stochastic integral isometries give
\[
 \E\sup_{t\le s\le t+\varepsilon}|X_s|^2
 \le 3(\kappa+1)^2\varepsilon^2
      +12(\sigma^2+\lambda\gamma^2)\varepsilon
 \le C\varepsilon.
\]
The spatial derivative bounds and \eqref{eq:state-dependent-transport} imply that $\partial_s\diffG{s}{x}{0}$ and $D_x\diffG{s}{x}{0}$ are bounded. Hence
\[
 |\diffG{s}{x}{0}-\diffG{t}{0}{0}|
\le C(|s-t|+|x|).
\]
Consequently,
\[
\left|\frac{J(u^{t,\varepsilon})-J(\bu)}{\varepsilon}-\diffG{t}{0}{0}\right|
 \le C\varepsilon+C\left(\E\sup_{t\le s\le t+\varepsilon}|X_s|^2\right)^{1/2}
 \longrightarrow0.
\]
This proves \eqref{eq:state-dependent-spike}. Since $\zeta_t>0$, \eqref{eq:state-dependent-threshold} is equivalent to $\diffG{t}{0}{0}<0$. Hence the spike lowers the cost for all sufficiently small $\varepsilon$.

\emph{Step 3. Global optimality.}
The bounds in Step~1 and \eqref{eq:state-dependent-L} give $L_M<\infty$ independently of $\varrho$. Since $U=\{0,1\}$, Theorem~\ref{thm:identity} gives
\begin{equation}\label{eq:state-dependent-global}
 J(u)-J(\bu)=\E\int_0^T\one_{\{u_s=0\}}\diffG{s}{X_{s-}^u}{0}\,\mathrm ds.
\end{equation}
It follows that
\[
 J(u)-J(\bar u)\ge\left(\frac{\varrho}{2}-L_M\right)
                 \E\int_0^T\one_{\{u_s=0\}}\,\mathrm ds.
\]
If $\varrho>2L_M$, the right-hand side is positive unless $u=1$ $m_0$-almost everywhere.
\end{proof}

\paragraph{Effect of the quadratic approximation.}
Since $R_t=0$, replacing the remainder by the quadratic term in \eqref{eq:quadratic-jump} gives
\[
\Delta\HH_t(0)+\tfrac12 P_{t-}(\sigma^2+\lambda\gamma^2)=\frac{\varrho}{2}
 +\frac{\sigma^2+\lambda\gamma^2}{2}e^{2\kappa(T-t)}>0
\]
for every $M$. The term $-Mx^4/(1+x^4)$ has zero second derivative at the origin but makes $\diffG{t}{0}{0}<0$ under \eqref{eq:state-dependent-threshold}. Thus the quadratic approximation misses a cost decrease here, whereas in Proposition~\ref{prop:cubic-counterexample} it excludes an optimal control.

\subsection{Optimal positions in a credit contract}\label{sec:credit}
Consider a single obligor whose default time $\tau$ is the first jump time of a Poisson process $N$ of intensity $\lambda>0$. The protection seller chooses a predictable position $u_t\in\{0,1\}$. One unit of protection earns a premium at rate $\pi>0$ until default and entails a unit payment at default. Put $S_t=\one_{\{N_{t-}=0\}}=\one_{\{t\le\tau\}}$. In discounted units, the cumulative payment satisfies
\begin{equation}\label{eq:credit-state}
 \mathrm dX_t^u=S_tu_t\,\mathrm dN_t
    =\lambda S_tu_t\dt+S_tu_t\,\mathrm d\widetilde N_t,\qquad X_0^u=0.
\end{equation}
To account for financing costs, we impose a nonlinear penalty on the cumulative payment. For $\alpha,\beta>0$, let
\begin{equation}\label{eq:credit-cost}
 J(u)=\E\left[g(X_T^u)-\pi\int_0^T S_tu_t\dt\right],
 \qquad g(x)=\chi(x)(x+\beta x^2+\alpha x^4),
\end{equation}
where $\chi\in C_c^\infty(\R)$ equals one on a neighborhood of $[0,1]$.

On $\{\tau\le T\}$, $X_T^u=u_\tau$, and otherwise $X_T^u=0$. Thus $g(X_T^u)=(1+\beta+\alpha)X_T^u$ for every admissible $u$. By predictability of $Su$, the compensation formula yields
\begin{equation}\label{eq:credit-threshold}
 J(u)-J(0)=\big[\lambda(1+\beta+\alpha)-\pi\big]\E\int_0^T S_tu_t\dt .
\end{equation}
Let $\pi_*=\lambda(1+\beta+\alpha)$. On $\{S_t=1\}$ the optimal position is zero if $\pi<\pi_*$ and one if $\pi>\pi_*$, up to $m_0$-null sets. After default the position is immaterial. If $\pi=\pi_*$, every admissible control is optimal.

We recover $\pi_*$ from \eqref{eq:maximum} at $\bu=0$. The coefficients at $\bu=0$ vanish, $\varphi(x)=x$ and $g\in C_c^\infty(\R)$, so Assumptions~\ref{ass:measurability}, \ref{ass:basic} and~\ref{ass:classical-jump} are satisfied. Since $\bx=0$, $\Phi_t(x)=g(x)$ and $\Psi=K=0$, we have $p=1$, $P=2\beta$ and $q=r=Q=R=0$. On $\{S_t=1\}$, taking $v=1$ gives
\[
 \Delta\HH_t(1)=\lambda-\pi,\qquad
 \mathcal R_t(1)=g(1)-g(0)-g'(0)=\beta+\alpha .
\]
Hence $\diffG{t}{0}{1}=S_t(\pi_*-\pi)$ and $\diffG{t}{0}{0}=0$. Thus \eqref{eq:maximum} holds at $\bu=0$ if and only if $\pi\le\pi_*$, which is also sufficient by \eqref{eq:credit-threshold}. The quadratic approximation $\tfrac12(P_{t-}+R_t)=\beta$ would exclude this optimal control whenever
\[
 \lambda(1+\beta)<\pi\le\lambda(1+\beta+\alpha).
\]
The quartic term raises the critical premium rate by $\lambda\alpha$ without changing either adjoint process at $\bu=0$.

\section{Concluding remarks}\label{sec:conclusion}
We derive a general stochastic maximum principle for predictable controls directly from the identity \eqref{eq:identity} for $J(u)-J(\bu)$. Under Assumptions~\ref{ass:measurability}, \ref{ass:basic} and~\ref{ass:classical-jump}, this identity holds for every admissible $u$. Applying this identity to spike variations of an optimal control yields the variational inequality without expanding the perturbed state process. We allow nonconvex $U$ and control-dependent diffusion and jump coefficients. Along $\bx$, the gradient and Hessian of the conditional expected cost $\Phi$ give the first- and second-order adjoint processes.

The change in jump size need not vanish as the spike interval shrinks. The new term $\int_E\mathcal R_t(e,v)\nu(\mathrm de)$ in \eqref{eq:maximum} retains the exact remainder \eqref{eq:remainder} of the random field $\VV_t^e=\Phi_{t-}+K_t(\cdot,e)$ immediately after the jump. If $D^2\VV_t^e$ is invariant along the segment joining the two possible states after the jump, the remainder reduces to the quadratic form in Tang and Li~\cite[(2.37)]{TangLi1994}. In general, this substitution can invalidate the necessary condition (Section~\ref{subsec:cubic-counterexample}). Even when the quadratic form is exact, omitting the jump $K_t$ of the random field may change the sign of the left-hand side of the variational inequality (Section~\ref{subsec:prejump-counterexample}).

It remains to weaken Assumption~\ref{ass:classical-jump} and to treat the case $\nu(E)=\infty$.
\paragraph{AI declaration.}
The authors used ChatGPT as an auxiliary tool to facilitate mathematical discussions, check mathematical derivations, and improve the presentation of the manuscript. The authors take full responsibility for the mathematical content and conclusions of this paper.

\end{document}